\documentclass[11pt,a4paper,reqno]{amsart}
\usepackage{amsmath,amssymb}
\usepackage[margin=29mm]{geometry}
\usepackage{xcolor}
\definecolor{citationblue}{RGB}{0,0,255}
\definecolor{crossrefred}{RGB}{171,32,43}
\usepackage[colorlinks=true,citecolor=citationblue,linkcolor=crossrefred,urlcolor=black]{hyperref}
\makeatletter
\g@addto@macro\@citestyle{\color{citationblue}}
\makeatother
\renewcommand*{\eqref}[1]{\textup{\ref{#1}}}
\numberwithin{equation}{section}
\newtheorem{theorem}{Theorem}[section]
\newtheorem{lemma}[theorem]{Lemma}
\newtheorem{proposition}[theorem]{Proposition}
\newtheorem{corollary}[theorem]{Corollary}
\theoremstyle{remark}
\newtheorem{remark}[theorem]{Remark}
\theoremstyle{definition}
\newtheorem{problem}[theorem]{Problem}

\DeclareMathOperator{\grad}{grad}
\DeclareMathOperator{\diver}{div}
\DeclareMathOperator{\tr}{tr}
\newcommand{\Id}{\mathrm{Id}}
\newcommand{\R}{\mathbb R}

\title{A spinorial proof of the Lawson conjecture}

\author[Y. H. Zhao]{Yuhang Zhao}
\address{School of Mathematics and Statistics, Hainan University, Haikou, China}
\email{yuhangzhao@hainanu.edu.cn}
\thanks{Y. H. Zhao is supported by a start-up grant from Hainan University (No. XJ2600004145).}

\date{}
\hypersetup{pdftitle={A spinorial proof of the Lawson conjecture},
  pdfsubject={Embedded minimal tori in the three-sphere}}

\begin{document}
\begin{abstract}
We use the Dirac operator of the polar torus to prove the Lawson
conjecture that every embedded minimal torus in the round three-sphere
is congruent to the Clifford torus. Brendle~\cite{Brendle} proved the
conjecture by a two-point function argument, and Hauswirth, Kilian, and
Schmidt~\cite{HauswirthKilianSchmidt} gave a proof using integrable systems.
For a minimal immersion $F\colon\Sigma\to S^3$ of a closed connected
oriented surface of arbitrary genus, we show that if the lowest
eigenvalue of the squared Dirac operator for the induced spin structure
is $1$, then the first positive Laplace eigenvalue is $2$ and its
eigenspace is spanned by the coordinate functions of $F$.
In particular, the Dirac version of Yau's conjecture implies the Laplace
version for closed embedded minimal surfaces in $S^3$.
\end{abstract}
\maketitle

\section{Introduction and main results}\label{sec:intro}

Lawson~\cite[Theorem~3 and p.~187]{Lawson} proved that every closed
embedded minimal surface in the round three-sphere is unknotted and
conjectured that the Clifford torus is the only embedded minimal torus
in $S^3$ up to congruence.

Montiel and Ros~\cite[Theorem~4]{MontielRos} showed that a minimal
immersion of a torus in $S^3$ is a Clifford embedding if its coordinate
functions are first Laplace eigenfunctions.
Urbano~\cite{Urbano} showed that a minimal torus in $S^3$ of Morse
index at most five is congruent to the Clifford torus.
Ros~\cite[Theorem~6]{Ros} proved the conjecture for embedded minimal
tori invariant under reflections in four mutually orthogonal hyperplanes of $\R^4$.
Marques and Neves~\cite[Theorem~B]{MarquesNeves} proved that every closed
embedded minimal surface of positive genus in $S^3$ has area at least
$2\pi^2$, with equality precisely for the Clifford torus up to congruence.

Brendle~\cite{Brendle} used a two-point function to prove that every
embedded minimal torus in $S^3$ has parallel second fundamental form
and is therefore congruent to the Clifford torus.
Hauswirth, Kilian, and Schmidt~\cite{HauswirthKilianSchmidt} later gave
a proof using integrable systems. We deduce the theorem from a Dirac
estimate on the polar torus.

\begin{theorem}[Lawson conjecture]\label{thm:lawson}
Every smooth embedded minimal torus in $S^3$ is congruent to the
Clifford torus.
\end{theorem}

For a minimal immersion $F\colon\Sigma\to S^3$ of a closed connected
surface, the equation $\Delta^\Sigma F=2F$ gives
$\lambda_1(\Delta^\Sigma)\leq 2$, where $\lambda_1(\Delta^\Sigma)$ is
the first positive Laplace eigenvalue. Yau~\cite[Problem~100]{Yau}
conjectured that equality holds for embedded surfaces and, more generally,
that the first positive Laplace eigenvalue of a closed embedded minimal
hypersurface in $S^{m+1}$ is $m$.

For closed embedded minimal hypersurfaces, Choi and Wang~\cite{ChoiWang}
obtained $\lambda_1\geq \frac{m}{2}$ from Reilly's formula~\cite{Reilly}.
Barros and Bessa~\cite{BarrosBessa} proved the strict inequality
$\lambda_1>\frac{m}{2}$, and Brendle~\cite[Theorem~5.1]{BrendleSurvey} gave a
direct proof for surfaces in $S^3$. For embedded minimal surfaces of fixed genus
$g$, the smooth compactness theorem of Choi and
Schoen~\cite[Theorem~1]{ChoiSchoen} then gives
$\lambda_1(\Delta^\Sigma)>1+\varepsilon_g$ for some $\varepsilon_g>0$.
Zhao~\cite{Zhao} obtained the estimate
\[
 \lambda_1(\Delta^\Sigma)\geq 1+C(\operatorname{arccot} k_{\max})^6,
\]
where $k_{\max}$ is the maximum of the larger principal curvature and
$C>0$ is an absolute constant.

In higher dimensions, Duncan, Sire, and Spruck~\cite{DuncanSireSpruck}
improved the Choi--Wang bound by a term of order $\frac{1}{\Lambda^6}$ for
large $\Lambda$, where $\Lambda=\max_\Sigma|\mathrm{II}|$ and
$\mathrm{II}$ denotes the second fundamental form of $\Sigma$.
Jim\'enez, Tapia Chinchay, and Zhou~\cite{JimenezTapiaZhou} improved
this to order $\frac{1}{\Lambda^2}$. Zhao~\cite{ZhaoHypersurfaces} obtained
a lower bound involving both $\min_\Sigma|\mathrm{II}|$ and $\Lambda$.
For $\Lambda>0$, this gives $\lambda_1>\frac{m}{2}+\frac{c_m}{\Lambda}$,
where $c_m>0$ depends only on $m$. When $|\mathrm{II}|$ is constant,
the bound gives $\lambda_1>(\frac{1}{2}+c)m$ for an absolute constant $c>0$.

The unit normal $N$ of a minimal torus $F\colon\Sigma\to S^3$ is
itself a minimal immersion into $S^3$, called the polar immersion.
We write $\widetilde\Sigma$ for the same oriented torus with its polar
metric $k^2g^\Sigma$, where $k$ is the positive principal curvature of $F$. The two metrics have the same area by Gauss--Bonnet.
Ros~\cite[Theorem~5]{Ros} proved that $N$ is embedded if $F$ is
embedded. When $\lambda_1(\Delta^\Sigma)=2$, Montiel and
Ros~\cite[Corollary~3 and Theorem~4]{MontielRos} used a conformal
area comparison for $F$ and $N$ to deduce $k\equiv1$. For free boundary minimal
annuli in a Euclidean unit ball, Fraser and Schoen~\cite[Theorem~1.2]{FraserSchoen}
showed that immersion by first Steklov eigenfunctions characterizes
the critical catenoid.

Agricola and Friedrich~\cite{AgricolaFriedrich} gave conformal upper
bounds for Dirac eigenvalues on tori. We adapt their test spinor in
Appendix~\ref{app:lawson}. For the trivial spin structure, Agricola,
Ammann, and Friedrich~\cite{AgricolaAmmannFriedrich} compared the
first positive Laplace and squared Dirac eigenvalues under conformal
deformations of a flat torus. For nontrivial spin structures, Ammann~\cite[Theorem~2.2]{Ammann}
bounded the absolute value of each Dirac eigenvalue from below when
$\int_{T^2}|K|\,dA<4\pi$, where $K$ denotes the Gaussian curvature
of the torus. Ammann and
B\"ar~\cite[Theorem~5.1]{AmmannBar} gave such a bound in terms of
area and spin-cut diameter. Ammann and
Humbert~\cite{AmmannHumbert} studied the first conformal Dirac
eigenvalue on tori.

Let $D^\Sigma$ denote the Dirac operator for the spin structure induced
by the minimal immersion, and $\lambda_1((D^\Sigma)^2)$ the lowest
eigenvalue of its square (possibly zero). Spherical Killing spinors
yield the upper bound $\lambda_1((D^\Sigma)^2)\leq1$ of B\"ar~\cite{Bar}.
If the surface is embedded, it bounds a domain of positive Ricci
curvature in $S^3$. The equality case of Hijazi, Montiel, and
Zhang~\cite[Theorem~6]{HijaziMontielZhang} then excludes nonzero
harmonic spinors. To prove Theorem~\ref{thm:lawson}, we use the
following result for immersions of arbitrary genus.

\begin{theorem}[The first Laplace eigenspace]\label{thm:scalar}
Let $F\colon\Sigma\to S^3$ be a smooth minimal immersion of a closed
connected oriented surface. If $\lambda_1((D^\Sigma)^2)=1$, then
\begin{equation}\label{eq:first-eigenspace}
 \begin{aligned}
  \lambda_1(\Delta^\Sigma)&=2,\\
  \ker_{\R}(\Delta^\Sigma-2\Id)
    &=\{\langle F,a\rangle_{\R^4}:a\in\R^4\}.
 \end{aligned}
\end{equation}
\end{theorem}

\begin{remark}\label{rem:examples}
The polar immersion $N\colon\widetilde\Sigma\to S^3$ of the Clifford
embedding $F\colon\Sigma\to S^3$ is again a Clifford embedding, so
$\lambda_1(\Delta^{\widetilde\Sigma})=2$. Applying
Proposition~\ref{prop:polar-estimate} to $N$, whose polar is $F$,
gives $\lambda_1((D^\Sigma)^2)=1$ for the spin structure induced by $F$.

For the torus double covers $F_{m,n}$ in Lawson's family with
$(m,n)\ne(1,1)$, we obtain
$\lambda_1((D^\Sigma)^2)\leq\frac{3}{8}$ for all four spin structures
on the parameter torus $\Sigma=\R^2/(2\pi\mathbb Z)^2$
of Appendix~\ref{app:lawson}.
\end{remark}

\begin{remark}
While preparing this manuscript, we learned of a preprint by Ge and
Yang~\cite{GeYang}. Their Theorem~1.4 shows that if a closed connected
embedded minimal hypersurface $M^m\subset S^{m+1}$ with the induced
spin structure satisfies $\lambda_1((D^M)^2)=\frac{m^2}{4}$, then
$\lambda_1(\Delta^M)=m$.
\end{remark}

We consider two questions. The first concerns the Dirac analogue of
Yau's conjecture for closed embedded minimal surfaces in $S^3$.
The second asks whether the eigenvalue implication in Theorem~\ref{thm:scalar}
can be reversed.

\begin{problem}[Dirac version of Yau's conjecture]\label{prob:dirac-yau}
For a closed connected embedded minimal surface $\Sigma$ in $S^3$,
is $\lambda_1((D^\Sigma)^2)=1$ for the induced spin structure?
\end{problem}

\begin{problem}\label{prob:converse}
Let $F\colon\Sigma\to S^3$ be a minimal immersion of a closed connected
oriented surface. If $\lambda_1(\Delta^\Sigma)=2$, must
$\lambda_1((D^\Sigma)^2)=1$ for the spin structure induced by $F$?
If the implication fails for immersions, does it hold for embeddings?
\end{problem}

\begin{remark}\label{rem:ginoux-yau}
Ginoux~\cite[discussion following Corollary~2.11]{GinouxSU} asked
whether $\frac{m^2}{4}(1+H^2)$ is the lowest eigenvalue of the squared
Dirac operator on a closed oriented hypersurface of constant mean
curvature $H$ in $S^{m+1}$ with the induced spin structure. Ginoux,
Habib, and Raulot~\cite[p.~81]{GinouxHabibRaulot} noted the analogy
with Yau's conjecture. For a minimal surface in $S^3$, this value is
$1$. By Theorem~\ref{thm:scalar}, an affirmative answer to
Problem~\ref{prob:dirac-yau} would also imply that the coordinate
functions of the immersion span the first positive Laplace eigenspace.
\end{remark}

\begin{remark}\label{rem:embedded-examples}
Several families of embedded minimal surfaces satisfy
$\lambda_1(\Delta^\Sigma)=2$, the hypothesis of Problem~\ref{prob:converse}.
Choe and Soret~\cite[Corollary~3.3]{ChoeSoret} proved this equality
for the surfaces $\xi_{m,k}$
of Lawson~\cite{LawsonSurfaces} and the surfaces of Karcher, Pinkall,
and Sterling~\cite{KarcherPinkallSterling}. For certain symmetric
doublings of an equatorial two-sphere, Kusner and
McGrath~\cite[Theorem~5.4]{KusnerMcGrath} showed that the coordinate
functions span the first eigenspace. Kapouleas and
McGrath~\cite{KapouleasMcGrath} proved that $\lambda_1(\Delta^\Sigma)=2$
for their doublings of the equator and of the Clifford torus.
Pigazzini~\cite{Pigazzini} proved the same equality for the stacked
Clifford tori of Wiygul~\cite{Wiygul} when the construction parameter
is sufficiently large. Karpukhin, Kusner, McGrath,
and Stern~\cite{KarpukhinKusnerMcGrathStern} constructed further embedded minimal surfaces in $S^3$ by first
eigenfunctions. These examples lead to a further question. Can one verify that $\lambda_1((D^\Sigma)^2)=1$ for the induced spin structure on each of these surfaces?
\end{remark}

\subsection*{Outline of the proof}

Let $F\colon\Sigma\to S^3$ be a minimal immersion of a torus. Its unit
normal defines the polar immersion $N\colon\widetilde\Sigma\to S^3$,
where $\widetilde\Sigma$ denotes the same oriented torus with the metric
$\widetilde g=N^*g_{S^3}$. We write $D^{\widetilde\Sigma}$ for the
Dirac operator of $(\widetilde\Sigma,\widetilde g)$ with the spin
structure induced by $N$. We prove the following implications:
\[
 \lambda_1(\Delta^\Sigma)>1
 \;\xrightarrow{\ \text{Proposition~\ref{prop:polar-estimate}}\ }\;
 \lambda_1\bigl((D^{\widetilde\Sigma})^2\bigr)=1
 \;\xrightarrow{\ \text{Theorem~\ref{thm:scalar}}\ }\;
 \lambda_1(\Delta^{\widetilde\Sigma})=2 .
\]
For an embedded minimal torus, the initial inequality
$\lambda_1(\Delta^\Sigma)>1$ follows from the estimate of Brendle~\cite[Theorem~5.1]{BrendleSurvey}.
This is the only use of embeddedness.

For the first implication, spherical Killing spinors give two unitary
frames of the polar spinor bundle, each consisting of eigenspinors of
$D^{\widetilde\Sigma}$ with eigenvalue $1$. We expand a polar spinor
in each frame. When we add the two coefficient identities, the terms
linear in the shape operator of $N$ cancel. The Dirichlet energy of
each coefficient is conformally invariant, and the remaining curvature
term satisfies $\widetilde k^2\,dA_{\widetilde g}=dA$, where
$\widetilde k$ is the positive principal curvature of $N$ and $dA$ is
the area measure induced by $F$. Subtracting the $L^2(dA)$ projection
onto the span of the four frame spinors makes the coefficients in both
frames mean zero. Since the frame spinors have eigenvalue $1$, this
subtraction preserves the quadratic form of
$(D^{\widetilde\Sigma})^2-D^{\widetilde\Sigma}$. The Poincar\'e
inequality on the original torus now excludes eigenvalues in $(0,1)$,
and the strict inequality $\lambda_1(\Delta^\Sigma)>1$ also rules out
zero. Along $N$, the vector $F$ is the unit normal, so Clifford
multiplication by $F$ anticommutes with $D^{\widetilde\Sigma}$.
This excludes eigenvalues in $(-1,0)$ as well.

The second implication follows from a result for minimal immersions
$F\colon\Sigma\to S^3$ of arbitrary genus. In positive genus, we fix
a real tangent field $X$ and minimize the quadratic form of
$(D^\Sigma)^2-\mathrm{Id}$ over the scalar coefficients of each of two
test spinors. Averaging the two minima gives an inequality for the
Hodge components of $X$ and $AX$, where $A$ is the shape operator of
$F$. Applied first to harmonic fields, this inequality allows us,
for any first Laplace eigenfunction $f$, to choose a harmonic field
$V$ such that $A(\grad^\Sigma f+V)$ has zero harmonic part. Applying
the inequality again, with $X=\grad^\Sigma f+V$, gives
$\lambda_1(\Delta^\Sigma)\geq2$. Since $\Delta^\Sigma F=2F$,
equality holds. In the equality case, the Dirac and Codazzi equations
show that every real first eigenfunction has the form
$f=\langle F,a\rangle$ for some $a\in\R^4$.

Returning to the torus, we apply Theorem~\ref{thm:scalar} to the
polar immersion $N$. Its coordinate functions therefore span the first
Laplace eigenspace of $\widetilde\Sigma$. By the theorem of Montiel
and Ros~\cite[Theorem~4]{MontielRos}, $N$ is congruent to the Clifford
embedding, and so is its polar $F$. Thus every minimal immersion of a
torus in $S^3$ satisfies $\lambda_1(\Delta^\Sigma)\leq1$ unless it is
congruent to the Clifford embedding.

The paper is organized as follows. Section~\ref{sec:polar-geometry}
recalls the geometry of the polar immersion. In
Section~\ref{sec:spinors}, we construct the two spinor frames and
derive the identities for the coefficients of a spinor in these
frames. Section~\ref{sec:laplace} proves Theorem~\ref{thm:scalar}
for minimal surfaces of arbitrary genus. In
Section~\ref{sec:polar-estimate}, we establish the Dirac estimate
on the polar torus. Section~\ref{sec:lawson-proof} combines these results to prove
Theorem~\ref{thm:lawson}. Appendix~\ref{app:lawson} gives an upper
bound for the lowest eigenvalue of the squared Dirac operator on
the torus double covers in Lawson's family.

\smallskip
\noindent\textbf{Acknowledgements.}
The author thanks Professor Yalong Shi for his help.

\section{Minimal surfaces and the polar map}\label{sec:polar-geometry}

Let $F\colon\Sigma\to S^3$ be a minimal immersion of a closed connected
oriented surface, and let $g^\Sigma=F^*g_{S^3}$. We choose the unit normal
$N$ so that $(F,dF(e_1),dF(e_2),N)$ is positively oriented in $\R^4$
whenever $(e_1,e_2)$ is a local positive orthonormal frame on $\Sigma$.
Let $J$ denote rotation by $\frac{\pi}{2}$ in the oriented tangent planes,
so $Je_1=e_2$ and $Je_2=-e_1$. We use the conventions
\begin{equation}\label{eq:weingarten}
 dN(X)=-dF(AX),\qquad \mathrm{II}(X,Y)=g^\Sigma(AX,Y)
\end{equation}
for the shape operator and second fundamental form. We write $\nabla^4$
for the Euclidean connection. For a vector field along $F$, its derivative
in the direction $dF(X)$ is computed using any local extension from the
immersed surface. On $\Sigma$,
$\nabla^\Sigma$ denotes both the Levi--Civita and the spin connection. Our scalar
Laplacian is $\Delta^\Sigma=-\diver^\Sigma\grad^\Sigma$. Unless otherwise
indicated, inner products of tangent vectors, tensor norms, the Gauss
curvature $K$, and the area measure $dA$ refer to $g^\Sigma$.

Since $A$ is symmetric and trace-free, the matrices of $A$, $J$, and $JA$
in the frame $(e_1,e_2)$ have the form
\[
 A=\begin{pmatrix}a&b\\ b&-a\end{pmatrix},\qquad
 J=\begin{pmatrix}0&-1\\ 1&0\end{pmatrix},\qquad
 JA=\begin{pmatrix}-b&a\\ a&b\end{pmatrix}.
\]
Write $\pm k$ for the principal curvatures, where $k=\frac{|A|}{\sqrt{2}}$.
The preceding matrices and the Gauss equation give
\begin{equation}\label{eq:gauss-codazzi}
 \begin{gathered}
 AJ=-JA,\qquad (JA)^*=JA,\qquad \tr(JA)=0,\\
 A^2=(JA)^2=k^2\Id,\qquad K=1-k^2 .
 \end{gathered}
\end{equation}

\begin{lemma}[Coordinate equations]\label{lem:coord}
The immersion and its unit normal satisfy
\begin{equation}\label{eq:coordinate}
 \Delta^\Sigma F=2F,\qquad \Delta^\Sigma N=2k^2N,\qquad
 N^*g_{S^3}=k^2g^\Sigma .
\end{equation}
Here the Laplacian acts on the Euclidean components of $F$ and $N$.
In particular,
\begin{equation}\label{eq:normal-mean}
 \int_\Sigma F\,dA=0,\qquad \int_\Sigma k^2N\,dA=0 .
\end{equation}
\end{lemma}

\begin{proof}
The Euclidean Gauss formula is
\begin{equation}\label{eq:euclidean-gauss}
 \nabla^4_{dF(X)}dF(Y)
 =dF(\nabla^\Sigma_XY)+g^\Sigma(AX,Y)N-g^\Sigma(X,Y)F .
\end{equation}
Fix a point and choose an orthonormal frame geodesic there. Taking the
negative trace of \eqref{eq:euclidean-gauss} gives
$\Delta^\Sigma F=2F-(\tr A)N=2F$. At the same point, differentiating
$dN(e_i)=-dF(Ae_i)$ as a Euclidean field along $F$ gives
\[
 \nabla^4_{dF(e_i)}dN(e_i)
 =-dF\big((\nabla^\Sigma_{e_i}A)e_i\big)
  -|Ae_i|^2N+g^\Sigma(e_i,Ae_i)F .
\]
By Codazzi, $\sum_i(\nabla^\Sigma_{e_i}A)e_i=\grad^\Sigma(\tr A)=0$.
Taking the negative trace now gives
$\Delta^\Sigma N=|A|^2N-(\tr A)F=2k^2N$.
Integration over the closed surface yields \eqref{eq:normal-mean}.
Finally, $g^\Sigma(AX,AY)=g^\Sigma(A^2X,Y)=k^2g^\Sigma(X,Y)$ and \eqref{eq:weingarten}
give the last identity in \eqref{eq:coordinate}.
\end{proof}

The polar map $N\colon\Sigma\to S^3$ is an immersion on $\{k>0\}$
and has zero differential at each umbilic. To describe the zeros of $k$,
choose a local conformal coordinate $z=x+iy$ compatible with the orientation. Write
$g^\Sigma=e^{2\sigma}(dx^2+dy^2)$ and put
$\partial_z=\frac{1}{2}(\partial_x-i\partial_y)$. Extend $\mathrm{II}$
complex bilinearly. The Hopf differential is
\begin{equation}\label{eq:hopf-coordinate}
 Q=Q_{zz}\,dz^2,\qquad Q_{zz}=\mathrm{II}(\partial_z,\partial_z),
 \qquad k^2=4e^{-4\sigma}|Q_{zz}|^2 .
\end{equation}
Indeed, writing $h_{ij}=\mathrm{II}(\partial_i,\partial_j)$, minimality
gives $h_{yy}=-h_{xx}$. Thus $Q_{zz}=\frac{1}{2}(h_{xx}-ih_{xy})$ and
$k^2=e^{-4\sigma}(h_{xx}^2+h_{xy}^2)$. In these coordinates
\[
 \nabla^\Sigma_{\partial_{\bar z}}\partial_z
 =\nabla^\Sigma_{\partial_z}\partial_{\bar z}=0,\qquad
 \nabla^\Sigma_{\partial_z}\partial_z=2\sigma_z\partial_z .
\]
Since $\mathrm{II}(\partial_{\bar z},\partial_z)=0$, Codazzi gives
\[
 \partial_{\bar z}Q_{zz}
 =(\nabla^\Sigma_{\partial_{\bar z}}\mathrm{II})(\partial_z,\partial_z)
 =(\nabla^\Sigma_{\partial_z}\mathrm{II})(\partial_{\bar z},\partial_z)=0 .
\]
Thus $Q$ is holomorphic, and its zeros are precisely the umbilics.
If $A\not\equiv0$, these zeros are isolated and, by compactness, finite.
If $A\equiv0$, then $F$ is totally geodesic.

\begin{lemma}[Contracted Ricci and Codazzi identities]\label{lem:traces}
For every smooth function $f$ and tangent field $Y$,
\begin{equation}\label{eq:contracted-ricci}
 \sum_{i=1}^2 \bigl(\nabla^\Sigma_{e_i}(\nabla^\Sigma)^2f\bigr)(e_i,Y)
   =-Y(\Delta^\Sigma f)+K\,Y(f),
\end{equation}
where $(\nabla^\Sigma)^2f$ denotes the Hessian and $(e_1,e_2)$ is any
local orthonormal frame. The corresponding contraction for $A$ is
\begin{equation}\label{eq:contracted-codazzi}
 \sum_{i=1}^2 (\nabla^\Sigma_{e_i}A)e_i=\grad^\Sigma(\tr A).
\end{equation}
\end{lemma}
\begin{proof}
Use the convention
$R^\Sigma(X,Y)=[\nabla^\Sigma_X,\nabla^\Sigma_Y]-\nabla^\Sigma_{[X,Y]}$.
In an orthonormal frame geodesic at the point under consideration,
symmetry of the Hessian and the Ricci identity give
\begin{align*}
 \sum_i \bigl(\nabla^\Sigma_{e_i}(\nabla^\Sigma)^2f\bigr)(e_i,e_j)
 &=\sum_i\big\langle
     \nabla^\Sigma_{e_i}\nabla^\Sigma_{e_j}\grad^\Sigma f,e_i\big\rangle\\
 &=-e_j(\Delta^\Sigma f)
   +\sum_i\big\langle R^\Sigma(e_i,e_j)\grad^\Sigma f,e_i\big\rangle\\
 &=-e_j(\Delta^\Sigma f)+K\,e_j(f).
\end{align*}
For the contracted Codazzi identity~\eqref{eq:contracted-codazzi},
use the self-adjointness of $\nabla^\Sigma_{e_i}A$ and Codazzi to write
\[
 \sum_i\big\langle(\nabla^\Sigma_{e_i}A)e_i,e_j\big\rangle
 =\sum_i\big\langle(\nabla^\Sigma_{e_j}A)e_i,e_i\big\rangle
 =e_j(\tr A).
\]
\end{proof}

\begin{lemma}[The polar metric on a torus]\label{lem:polar}
If $\Sigma$ is a torus, then $k>0$ everywhere and $N$ is a minimal
immersion with oriented unit normal $F$. Let $\widetilde\Sigma$ denote
$\Sigma$ with its original orientation and the metric induced by $N$.
The polar metric, shape operator, and positive principal curvature are
\[
 \widetilde g=k^2g^\Sigma,\qquad
 \widetilde A=A^{-1},\qquad \widetilde k=\frac{1}{k}.
\]
In particular,
\begin{equation}\label{eq:polar-measure}
 \begin{gathered}
  dA_{\widetilde g}=k^2\,dA,\qquad \widetilde k^2\,dA_{\widetilde g}=dA,\\
  \operatorname{Area}(\widetilde\Sigma,\widetilde g)
       =\operatorname{Area}(\Sigma,g^\Sigma).
 \end{gathered}
\end{equation}
\end{lemma}

\begin{proof}
If $A\equiv0$, then $F$ is totally geodesic, which is impossible for a torus.
Thus $Q\not\equiv0$. A nonzero holomorphic quadratic
differential on a torus has no zeros, so
\eqref{eq:hopf-coordinate} gives $k>0$ everywhere. The formula for
the polar metric follows from \eqref{eq:coordinate}.

Since $dN=-dF\circ A$ and $A$ is invertible, $dN(T\Sigma)$ and
$dF(T\Sigma)$ are the same subbundle of $\Sigma\times\R^4$.
Hence $F$ is a unit normal along $N$.
In the adapted frame, interchanging $F$ and $N$ reverses orientation.
Replacing $dF$ by $dN=dF\circ(-A)$ reverses the tangent orientation
as well, since $\det(-A)=-k^2$. The two reversals make $F$ the oriented
unit normal along $N$. The Weingarten equation for $N$ reads
\[
 dF(X)=-dN(\widetilde A X)=dF(A\widetilde A X).
\]
It follows that $\widetilde A=A^{-1}$, with principal curvatures
$\pm \frac{1}{k}$. In particular $N$ is minimal. The area form is
$dA_{\widetilde g}=k^2\,dA$, and Gauss--Bonnet on the torus gives
\[
 \int_\Sigma k^2\,dA=\int_\Sigma(1-K)\,dA=\int_\Sigma dA .
\]
\end{proof}

\section{Geometric eigenspinors and their coefficient functions}
\label{sec:spinors}

We use the spin structure induced by $F\colon\Sigma\to S^3$.
For a minimal immersion, the two signs of the spherical Killing constant
give two unitary frames of surface eigenspinors with eigenvalue $1$.
We compute the Dirichlet energies of the coefficients of a spinor in
these frames.

We write $\nabla^4,\gamma^4$ on $\R^4$ and $\nabla,\gamma$ on $S^3$
for the connection and Clifford action, using the same notation for
the Levi--Civita and spin connections. The Hermitian product is
complex-linear in its first entry. For tangent vectors $U,V$ to $S^3$,
\begin{equation}\label{eq:clifford-relations}
 \gamma(U)\gamma(V)+\gamma(V)\gamma(U)
   =-2\langle U,V\rangle\Id,\qquad \gamma(U)^*=-\gamma(U).
\end{equation}
The same relations hold for $\gamma^4$ and $\gamma^\Sigma$ with their
respective metrics.

\subsection{Spherical and hypersurface spinors}

\subsubsection*{The Euclidean half-spin bundles}
Fix a positively oriented parallel orthonormal frame $(v_0,v_1,v_2,v_3)$
of $\R^4$ and a lift to the spin frame bundle. In this trivialization
$\mathbb S\R^4=\R^4\times\Delta_4$, where $\Delta_4\simeq\mathbb C^4$.
A vector with components $y^\mu$ acts by the fixed matrices
$\gamma^4(v_\mu)$ through $\gamma^4(y)=\sum_{\mu=0}^3 y^\mu\gamma^4(v_\mu)$.
Set
\[
 \Omega_4=\gamma^4(v_0)\gamma^4(v_1)\gamma^4(v_2)\gamma^4(v_3).
\]
The endomorphism $\Omega_4$ is independent of the positive orthonormal
frame. Its square is $\Id$ and its $\varepsilon$-eigenspace
$\Delta_4^\varepsilon$ has complex dimension two for each
$\varepsilon=\pm1$. These eigenspaces give the Euclidean half-spin
bundles $\mathbb S^\varepsilon\R^4=\R^4\times\Delta_4^\varepsilon$.
Clifford multiplication anticommutes with $\Omega_4$, so a unit vector
acts unitarily from either half-spin space to the other.

\subsubsection*{Spinors on the sphere}
Let $\iota\colon S^3\hookrightarrow\R^4$ be the inclusion. The position
field $\iota$ is the outward unit normal, and we identify tangent vectors
to $S^3$ with their images under $d\iota$. For the boundary orientation,
the positive Euclidean half-spin bundle along $\iota$ represents
$\mathbb S S^3$ \cite{LawsonMichelsohn,Bar}, with Clifford action
\begin{equation}\label{eq:half-spin-action}
 \gamma(Y)=\gamma^4(Y)\gamma^4(\iota),\qquad Y\in TS^3 .
\end{equation}
For a positive orthonormal frame $(E_1,E_2,E_3)$ on $S^3$,
$(\iota,E_1,E_2,E_3)$ is positive in $\R^4$. Hence
$\gamma(E_1)\gamma(E_2)\gamma(E_3)=-\Omega_4=-\Id$ on $\mathbb S S^3$.

Choose a unitary basis $(\xi_1^\varepsilon,\xi_2^\varepsilon)$ of each
$\Delta_4^\varepsilon$. In the fixed Euclidean spin frame, set
\[
 \Psi_a^+=\xi_a^+,\qquad
 \Psi_a^-=\gamma^4(\iota)\xi_a^-,\qquad a=1,2 .
\]
Both pairs are unitary frames of $\mathbb S S^3$, since $\gamma^4(\iota)$
maps negative half-spinors unitarily to positive ones.

\subsubsection*{Restriction to a surface}
Let $F\colon\Sigma\to S^3$ be an oriented immersion with unit normal
$N$ as in Section~\ref{sec:polar-geometry}. For a local positive orthonormal
frame $(e_1,e_2)$ on $\Sigma$, the frame $(dF(e_1),dF(e_2),N)$ along
$F$ is positive. Lifting these adapted frames gives the induced spin
structure and identifies surface spinors with spherical spinors along $F$.
For $X$ tangent to $\Sigma$, write $\gamma(X)=\gamma(dF(X))$.
Then
\begin{equation}\label{eq:surface-clifford}
 \gamma^\Sigma(X)=\gamma(X)\gamma(N),\qquad
 \gamma^\Sigma(X)\gamma(N)=-\gamma(N)\gamma^\Sigma(X).
\end{equation}
In a local orthonormal frame $(e_1,e_2)$ the surface Dirac operator is
\[
 D^\Sigma\Phi=\sum_{j=1}^2\gamma^\Sigma(e_j)\nabla^\Sigma_{e_j}\Phi .
\]

For the spinorial Gauss formula, see
Bourguignon et al.~\cite[Sec.~2.4.1]{BourguignonHijaziEtAl} and
Hijazi, Montiel, and Zhang~\cite[Sec.~2, Eq.~(7)]{HijaziMontielZhang}.

\begin{proposition}[Spinorial Gauss formula]
\label{prop:spin-gauss}
For tangent fields $Y$ on $S^3$ and $X$ on $\Sigma$, choose local
ambient extensions with $\bar Y\circ\iota=d\iota(Y)$ and
$\bar X\circ F=dF(X)$. If $\phi=\Phi\circ\iota$ for a positive
Euclidean half-spinor $\Phi$, then
\[
 \nabla_Y\phi
 =(\nabla^4_{\bar Y}\Phi)\circ\iota
   +\frac{1}{2}\gamma^4(Y)\gamma^4(\iota)\phi .
\]
If $\psi=\Psi\circ F$ for a spherical spinor $\Psi$, then
\begin{equation}\label{eq:spin-gauss}
 \nabla^\Sigma_X\psi
 =(\nabla_{\bar X}\Psi)\circ F
   -\frac{1}{2}\gamma(AX)\gamma(N)\psi .
\end{equation}
Moreover, Clifford multiplication by $N$ is parallel for $\nabla^\Sigma$
and anticommutes with the surface Dirac operator,
\begin{equation}\label{eq:normal-anticommutation}
 D^\Sigma\bigl(\gamma(N)\psi\bigr)=-\gamma(N)D^\Sigma\psi .
\end{equation}
\end{proposition}

\begin{proof}
For tangent fields $Y,Z$ on $S^3$ with Euclidean extensions
$\bar Y,\bar Z$ as above, the ordinary Gauss formula reads
\[
 (\nabla^4_{\bar Y}\bar Z)\circ\iota
 =d\iota(\nabla_Y Z)-\langle Y,Z\rangle\iota .
\]
Thus the shape operator for the outward normal is $-\Id$, and the
spinorial Gauss formula gives the first identity.

Choose a local positive orthonormal frame $(e_1,e_2)$ on $\Sigma$ and
extend the adapted frame to a local orthonormal frame $(E_1,E_2,\nu)$
on $S^3$, so $E_j\circ F=dF(e_j)$ and $\nu\circ F=N$.
The ordinary Gauss formula along $F$ gives
\[
 (\nabla_{\bar X}E_j)\circ F
 =dF(\nabla^\Sigma_X e_j)+g^\Sigma(AX,e_j)N .
\]
In a spin lift of this frame, the tangential terms give $\nabla^\Sigma_X$
because $\gamma(e_i)\gamma(e_j)=\gamma^\Sigma(e_i)\gamma^\Sigma(e_j)$.
The mixed terms give
\[
 (\nabla_{\bar X}\Psi)\circ F-\nabla^\Sigma_X\psi
 =\frac{1}{2}\sum_{j=1}^2 g^\Sigma(AX,e_j)
       \gamma(e_j)\gamma(N)\psi
 =\frac{1}{2}\gamma(AX)\gamma(N)\psi ,
\]
which proves \eqref{eq:spin-gauss}.

Finally, $\gamma(N)\psi$ is the restriction of $\gamma(\nu)\Psi$.
Applying \eqref{eq:spin-gauss} and using
$(\nabla_{\bar X}\nu)\circ F=-dF(AX)$ gives
\[
 \nabla^\Sigma_X\bigl(\gamma(N)\psi\bigr)
 =\gamma(N)\bigl((\nabla_{\bar X}\Psi)\circ F\bigr)
    -\frac{1}{2}\gamma(AX)\psi
 =\gamma(N)\nabla^\Sigma_X\psi .
\]
Thus $\gamma(N)$ is parallel for the surface spin connection.
Taking the Clifford trace and using the anticommutation of $\gamma(N)$
with each $\gamma^\Sigma(e_j)$ gives \eqref{eq:normal-anticommutation}.
\end{proof}

Differentiating the coefficients of $\Psi_a^+$ and $\Psi_a^-$ in the
fixed Euclidean spin frame gives $Y(\Psi_a^+)=0$ and
$Y(\Psi_a^-)=\gamma^4(Y)\xi_a^-=-\gamma(Y)\Psi_a^-$.
Proposition~\ref{prop:spin-gauss} therefore gives the Killing equations
\begin{equation}\label{eq:spherical-killing}
 \nabla_Y\Psi_a^\varepsilon
   =\frac{\varepsilon}{2}\gamma(Y)\Psi_a^\varepsilon .
\end{equation}

For real tangent fields $X,Y$ and spinor fields $\Phi,\Psi$, the
Clifford relations give
\begin{equation}\label{eq:surface-clifford-relations}
 \begin{aligned}
  \gamma^\Sigma(X)\gamma^\Sigma(Y)+\gamma^\Sigma(Y)\gamma^\Sigma(X)
    &=-2g^\Sigma(X,Y)\Id,\\
  \langle\gamma^\Sigma(X)\Phi,\Psi\rangle
    &=-\langle\Phi,\gamma^\Sigma(X)\Psi\rangle,\\
  \operatorname{Re}\langle\gamma^\Sigma(X)\Phi,\gamma^\Sigma(Y)\Phi\rangle
    &=g^\Sigma(X,Y)|\Phi|^2 .
 \end{aligned}
\end{equation}

The surface spin connection $\nabla^\Sigma$ preserves the Hermitian product
and Clifford multiplication, so
\begin{equation}\label{eq:clifford-leibniz}
 \begin{aligned}
  X\langle\Phi,\Psi\rangle
    &=\langle\nabla^\Sigma_X\Phi,\Psi\rangle
      +\langle\Phi,\nabla^\Sigma_X\Psi\rangle,\\
  \nabla^\Sigma_X\bigl(\gamma^\Sigma(Y)\Phi\bigr)
    &=\gamma^\Sigma(\nabla^\Sigma_XY)\Phi
      +\gamma^\Sigma(Y)\nabla^\Sigma_X\Phi .
 \end{aligned}
\end{equation}

\begin{theorem}[Schr\"odinger--Lichnerowicz formula]\label{thm:lichnerowicz}
The square of the surface Dirac operator satisfies
\begin{equation}\label{eq:surface-lichnerowicz}
 (D^\Sigma)^2=(\nabla^\Sigma)^*\nabla^\Sigma+\frac{K}{2}\Id .
\end{equation}
If $\Sigma$ is closed, then for every smooth spinor $\Phi$,
\[
 \int_\Sigma |D^\Sigma\Phi|^2\,dA
   =\int_\Sigma |\nabla^\Sigma\Phi|^2\,dA
      +\frac{1}{2}\int_\Sigma K|\Phi|^2\,dA .
\]
\end{theorem}
\begin{proof}
The curvature term in the formula of Lichnerowicz~\cite{Lichnerowicz}
is $\frac{\operatorname{Scal}}{4}=\frac{K}{2}$ on a surface.
Integration against $\Phi$ gives the second identity.
\end{proof}

On a closed surface $D^\Sigma$ is self-adjoint on $L^2$ with domain
$H^1$. Its spectrum is discrete and its eigenspinors are smooth.
Let $0\leq\mu_1<\mu_2<\cdots$ be its distinct nonnegative eigenvalues.
By \eqref{eq:normal-anticommutation} and $\gamma(N)^2=-\Id$,
$\gamma(N)$ identifies the eigenspaces for $\mu$ and $-\mu$. Hence
\[
 \operatorname{Spec}(D^\Sigma)=\{\,\pm\mu_j:j\geq1\,\},
 \qquad
 \operatorname{Spec}\bigl((D^\Sigma)^2\bigr)=\{\,\mu_j^2:j\geq1\,\}.
\]
Here $\mu_1=0$ precisely when $D^\Sigma$ has a nonzero harmonic spinor.
The lowest eigenvalue of $(D^\Sigma)^2$ has the variational characterization
\[
 \lambda_1\bigl((D^\Sigma)^2\bigr)=\mu_1^2
   =\inf_{0\ne\Phi\in C^\infty(\mathbb S\Sigma)}
     \frac{\|D^\Sigma\Phi\|_{L^2}^2}{\|\Phi\|_{L^2}^2}.
\]
In particular, if $\lambda_1((D^\Sigma)^2)=1$, then
$\|D^\Sigma\Phi\|_{L^2}^2\geq\|\Phi\|_{L^2}^2$, with equality
precisely when $(D^\Sigma)^2\Phi=\Phi$.

\subsection{The geometric eigenspinors}
For the rest of this section let $F$ be a minimal immersion of a closed
oriented surface, and write
$\chi_a^\varepsilon=\Psi_a^\varepsilon\circ F$ for the restricted
Killing spinors.

\begin{proposition}\label{prop:frames}
For each fixed $\varepsilon\in\{+1,-1\}$ the spinors
\begin{equation}\label{eq:geometric-frame}
 \psi_a^\varepsilon=
    \frac{1}{\sqrt{2}}\bigl(\Id+\varepsilon\gamma(N)\bigr)
          \chi_a^\varepsilon,\qquad a=1,2 ,
\end{equation}
form a global unitary frame of $\mathbb S\Sigma$. For $X\in T\Sigma$,
\begin{equation}\label{eq:frame-derivative}
 \begin{aligned}
 \nabla_X^\Sigma\psi_a^\varepsilon
   &=-\frac{1}{2}\bigl(\gamma(X)\gamma(N)+\varepsilon\gamma(AX)\bigr)
       \psi_a^\varepsilon,\\
 D^\Sigma\psi_a^\varepsilon&=\psi_a^\varepsilon .
 \end{aligned}
\end{equation}
\end{proposition}
\begin{proof}
Fix $a$ and $\varepsilon$, and abbreviate $\chi_a^\varepsilon$ and
$\psi_a^\varepsilon$ to $\chi$ and $\psi$.
 By \eqref{eq:spherical-killing} and \eqref{eq:spin-gauss},
\begin{equation}\label{eq:restricted-killing}
 2\nabla_X^\Sigma\chi
   =\bigl(\varepsilon\gamma(X)-\gamma(AX)\gamma(N)\bigr)\chi
   =\bigl(\varepsilon\gamma(X)+\gamma(N)\gamma(AX)\bigr)\chi .
\end{equation}
Since $\gamma(N)$ is parallel for $\nabla^\Sigma$, we may pass the
factor in \eqref{eq:geometric-frame} through the derivative. For the
two terms in \eqref{eq:restricted-killing}, the Clifford relations give
\begin{align*}
 (\Id+\varepsilon\gamma(N))\,\varepsilon\gamma(X)
   &=\varepsilon\gamma(X)-\gamma(X)\gamma(N)
    =-\gamma(X)\gamma(N)(\Id+\varepsilon\gamma(N)),\\
 (\Id+\varepsilon\gamma(N))\gamma(N)\gamma(AX)
   &=\gamma(N)\gamma(AX)-\varepsilon\gamma(AX)
    =-\varepsilon\gamma(AX)(\Id+\varepsilon\gamma(N)).
\end{align*}
It follows that
\[
 2\nabla_X^\Sigma\psi
     =-\bigl(\gamma(X)\gamma(N)+\varepsilon\gamma(AX)\bigr)\psi .
\]

Take the Clifford trace in an orthonormal principal basis $(e_1,e_2)$ at a point,
with $Ae_j=\kappa_j e_j$. By \eqref{eq:surface-clifford},
\[
 2D^\Sigma\psi
   =-\sum_{j=1}^2\bigl(\gamma(e_j)\gamma(N)\bigr)^2\psi
    -\varepsilon\sum_{j=1}^2\kappa_j
        \gamma(e_j)\gamma(N)\gamma(e_j)\psi .
\]
The first sum contributes $2\psi$. Since
$\gamma(e_j)\gamma(N)\gamma(e_j)=\gamma(N)$, the second contributes
$-\varepsilon(\tr A)\gamma(N)\psi=0$ by minimality.
\end{proof}

\subsection{The scalar coefficients and the change of frame}
For a smooth spinor $\Phi$ let
$f_a^\varepsilon=\langle\Phi,\psi_a^\varepsilon\rangle$.
Thus $\Phi=\sum_a f_a^\varepsilon\psi_a^\varepsilon$ for either sign.
We extend $\grad^\Sigma$ and $\Delta^\Sigma$ complex linearly. For
$f=u+iv$ with $u,v$ real, we write
$|\grad^\Sigma f|^2=|\grad^\Sigma u|^2+|\grad^\Sigma v|^2$.

\begin{lemma}\label{lem:coeff-laplacian}
In a local orthonormal frame $(e_1,e_2)$,
\begin{align}
 \Delta^\Sigma f_a^\varepsilon
 &=\langle(D^\Sigma)^2\Phi,\psi_a^\varepsilon\rangle
       +k^2 f_a^\varepsilon \notag\\
 &\quad+\sum_{j=1}^2\left\langle\nabla^\Sigma_{e_j}\Phi,
      \bigl(\gamma(e_j)\gamma(N)+\varepsilon\gamma(Ae_j)\bigr)
                \psi_a^\varepsilon\right\rangle .
 \label{eq:coeff-laplacian}
\end{align}
\end{lemma}
\begin{proof}
Choose the frame to be geodesic at the point under consideration.
Applying the first identity in \eqref{eq:clifford-leibniz} twice gives
\begin{align*}
 \Delta^\Sigma\langle\Phi,\Psi\rangle
  ={}&\langle(\nabla^\Sigma)^*\nabla^\Sigma\Phi,\Psi\rangle
      +\langle\Phi,(\nabla^\Sigma)^*\nabla^\Sigma\Psi\rangle\\
    &-2\sum_{j=1}^2
      \langle\nabla^\Sigma_{e_j}\Phi,\nabla^\Sigma_{e_j}\Psi\rangle .
\end{align*}
For $\Psi=\psi_a^\varepsilon$, \eqref{eq:surface-lichnerowicz} gives
$(\nabla^\Sigma)^*\nabla^\Sigma\Psi=(1-\frac{K}{2})\Psi$.
Applying the same formula to $\Phi$ shows that the first two terms
sum to $\langle(D^\Sigma)^2\Phi,\Psi\rangle+(1-K)f_a^\varepsilon$,
with $1-K=k^2$. Substituting
\eqref{eq:frame-derivative} in the last sum gives
\eqref{eq:coeff-laplacian}.
\end{proof}

The change of frame has entries
\begin{equation}\label{eq:linear-overlap}
 u_{ab}:=\langle\psi_b^+,\psi_a^-\rangle
       =\langle\xi_b^+,\gamma^4(N)\xi_a^-\rangle .
\end{equation}
To verify the second equality, use $\chi_b^+=\xi_b^+$,
$\chi_a^-=\gamma^4(F)\xi_a^-$ and $\gamma(N)=\gamma^4(N)\gamma^4(F)$.
Taking the adjoint of the factor multiplying $\chi_b^+$ in
\eqref{eq:geometric-frame} gives
\begin{align*}
 \langle\psi_b^+,\psi_a^-\rangle
 &=\left\langle\xi_b^+,\frac{1}{2}(\Id-\gamma(N))^2
                             \gamma^4(F)\xi_a^-\right\rangle\\
 &=\langle\xi_b^+,-\gamma(N)\gamma^4(F)\xi_a^-\rangle
   =\langle\xi_b^+,\gamma^4(N)\xi_a^-\rangle .
\end{align*}
Since each frame is unitary,
\[
 \psi_b^+=\sum_{a=1}^2 u_{ab}\psi_a^-,\qquad
 \psi_a^-=\sum_{b=1}^2 \overline{u_{ab}}\psi_b^+ .
\]
By \eqref{eq:linear-overlap}, each $u_{ab}$ is a linear combination
of the four real coordinates of $N$ with constant complex coefficients.
Equations~\eqref{eq:coordinate} and~\eqref{eq:normal-mean} therefore give
\begin{equation}\label{eq:weighted-overlaps}
 \Delta^\Sigma u_{ab}=2k^2u_{ab},\qquad
 \int_\Sigma k^2u_{ab}\,dA=0 .
\end{equation}

\begin{corollary}\label{cor:four-eigenspinors}
On a closed oriented minimal surface, for $a,b\in\{1,2\}$ and
$\sigma,\varepsilon\in\{+1,-1\}$,
\begin{equation}\label{eq:weighted-frames}
 \int_\Sigma k^2\langle\psi_b^\sigma,\psi_a^\varepsilon\rangle\,dA
    =\delta_{ab}\delta_{\sigma\varepsilon}\int_\Sigma k^2\,dA .
\end{equation}
If $F$ is not totally geodesic, the four frame spinors are linearly
independent over $\mathbb C$.
\end{corollary}
\begin{proof}
For equal signs the identity follows from pointwise orthonormality.
For opposite signs it follows from \eqref{eq:weighted-overlaps} and
conjugate symmetry. If $A\not\equiv0$, the weighted Gram matrix of the
four sections is $\bigl(\int_\Sigma k^2\,dA\bigr)\Id$ with positive
diagonal entries. Hence the sections are linearly independent over $\mathbb C$.
\end{proof}

\subsection{The Dirichlet energies of the coefficients}
\begin{proposition}\label{prop:coefficient-energy}
Let $F\colon\Sigma\to S^3$ be a minimal immersion of a closed oriented
surface. For every smooth surface spinor $\Phi$ with coefficients
$f_a^\varepsilon=\langle\Phi,\psi_a^\varepsilon\rangle$,
\begin{equation}\label{eq:coefficient-energy}
 \sum_{\varepsilon=\pm1}\sum_{a=1}^2
   \int_\Sigma |\grad^\Sigma f_a^\varepsilon|^2\,dA
 =2\int_\Sigma\bigl(
   \langle((D^\Sigma)^2-D^\Sigma)\Phi,\Phi\rangle
   +k^2|\Phi|^2\bigr)\,dA .
\end{equation}
\end{proposition}
\begin{proof}
Fix $\varepsilon$. Multiply \eqref{eq:coeff-laplacian} by
$\overline{f_a^\varepsilon}$ and sum over $a$. For any complex-linear
endomorphism $B$ of the spinor fiber, the frame expansion gives
\[
 \sum_a\overline{f_a^\varepsilon}
    \langle\nabla^\Sigma_{e_j}\Phi,B\psi_a^\varepsilon\rangle
    =\langle\nabla^\Sigma_{e_j}\Phi,B\Phi\rangle .
\]
Since $\gamma(e_j)\gamma(N)=\gamma^\Sigma(e_j)$, skew-adjointness
in \eqref{eq:surface-clifford-relations} gives
\begin{align*}
 \sum_{j=1}^2\langle\nabla^\Sigma_{e_j}\Phi,\gamma(e_j)\gamma(N)\Phi\rangle
 &=-\left\langle\sum_{j=1}^2\gamma^\Sigma(e_j)\nabla^\Sigma_{e_j}\Phi,\Phi\right\rangle\\
 &=-\langle D^\Sigma\Phi,\Phi\rangle .
\end{align*}
Consequently,
\begin{align*}
 \sum_a\overline{f_a^\varepsilon}\,\Delta^\Sigma f_a^\varepsilon
 &=\langle((D^\Sigma)^2-D^\Sigma)\Phi,\Phi\rangle+k^2|\Phi|^2\\
 &\quad+\varepsilon\sum_j
        \langle\nabla^\Sigma_{e_j}\Phi,\gamma(Ae_j)\Phi\rangle .
\end{align*}
On adding the two identities, the terms involving $A$ cancel
pointwise. Integration by parts gives
\[
 \int_\Sigma
      \overline{f_a^\varepsilon}\,\Delta^\Sigma f_a^\varepsilon\,dA
     =\int_\Sigma|\grad^\Sigma f_a^\varepsilon|^2\,dA .
\]
This gives \eqref{eq:coefficient-energy}, whose right-hand side is
real by self-adjointness of $D^\Sigma$.
\end{proof}

\subsection{A real orthonormal frame}
For the test spinors in Section~\ref{sec:laplace} we use the real inner
product $\operatorname{Re}\langle\cdot,\cdot\rangle$ on each spinor fiber.

\begin{lemma}\label{lem:real-spherical-components}
Fix a smooth unit spinor $\psi$ on $\Sigma$. For any local positive
orthonormal frame $(e_1,e_2)$, the four spinors
\[
 \psi,\qquad \gamma(e_1)\gamma(N)\psi,\qquad
 \gamma(e_2)\gamma(N)\psi,\qquad \gamma(N)\psi
\]
form a real orthonormal basis in each fiber over the frame domain.
Every smooth spinor $\Phi$ on $\Sigma$ has a unique expression
\begin{equation}\label{eq:real-spherical-components}
 \Phi=u\psi+\gamma(X)\gamma(N)\psi+v\gamma(N)\psi,
 \qquad |\Phi|^2=u^2+|X|^2+v^2 ,
\end{equation}
where $u,v\in C^\infty(\Sigma,\R)$ and $X$ is a smooth real tangent field
on $\Sigma$.
\end{lemma}
\begin{proof}
By \eqref{eq:clifford-relations}, the three endomorphisms acting on
$\psi$ are skew-adjoint, square to $-\Id$, and anticommute in pairs.
For two distinct such endomorphisms $B,C$, the product $BC$ is
therefore skew-adjoint, so
\[
 \operatorname{Re}\langle B\psi,C\psi\rangle
   =-\operatorname{Re}\langle\psi,BC\psi\rangle=0 .
\]
Each $B\psi$ has unit length and is orthogonal to $\psi$ for the real
inner product. The spinor fiber has real dimension four, proving the
basis assertion. The coefficients are given by
\begin{align*}
 u&=\operatorname{Re}\langle\Phi,\psi\rangle,\qquad
 v=\operatorname{Re}\langle\Phi,\gamma(N)\psi\rangle,\\
 g^\Sigma(X,Y)&=\operatorname{Re}\langle\Phi,
                     \gamma(Y)\gamma(N)\psi\rangle\qquad(Y\in T\Sigma).
\end{align*}
These formulas define $u,v$ and the one-form $g^\Sigma(X,\cdot)$
smoothly on all of $\Sigma$, so its metric dual $X$ is smooth as well.
\end{proof}

\section{From the Dirac bound to the first Laplace eigenspace}
\label{sec:laplace}

Let $F\colon\Sigma\to S^3$ be a minimal immersion of a closed connected
oriented surface. If $\Sigma$ has genus zero, the theorem of
Calabi~\cite{Calabi} implies that $F$ maps $\Sigma$ isometrically
onto an equatorial two-sphere. Its first positive Laplace eigenvalue
is $2$, and the coordinate functions of $F$ span its first eigenspace.
Assume henceforth that $\Sigma$ has positive genus and
$\lambda_1((D^\Sigma)^2)=1$.

Write $(\cdot,\cdot)$ and
$\|\cdot\|$ for the real $L^2(\Sigma,dA)$ inner product and norm,
using the real part of the Hermitian product on spinors. The
Rayleigh principle gives
\begin{equation}\label{eq:dirac-quadratic}
 \mathcal Q(\eta):=\|D^\Sigma\eta\|^2-\|\eta\|^2\geq0
\end{equation}
for every smooth spinor $\eta$. For each sign $\varepsilon=\pm1$ of
the Killing constant, fix one of the global unit eigenspinors
$\psi_\varepsilon$ in the corresponding frame~\eqref{eq:geometric-frame}.

\subsection{The action of the surface Dirac operator}

For a local positive orthonormal frame $(e_1,e_2)$, the oriented spherical
frame $(dF(e_1),dF(e_2),N)$ has Clifford product $-\Id$. Hence
\eqref{eq:surface-clifford} gives
$\gamma^\Sigma(e_1)\gamma^\Sigma(e_2)=\gamma(e_1)\gamma(e_2)=\gamma(N)$.
Using $Je_1=e_2$ and $Je_2=-e_1$, we obtain
$\gamma^\Sigma(Y)\gamma(N)=-\gamma^\Sigma(JY)$ for every $Y\in T\Sigma$.
Together with \eqref{eq:surface-clifford} this gives
$\gamma(Y)=\gamma^\Sigma(JY)$, so \eqref{eq:frame-derivative} becomes
\begin{equation}\label{eq:intrinsic-geometric-spinor}
 \nabla_X^\Sigma\psi_\varepsilon
   =-\frac{1}{2}\gamma^\Sigma(X+\varepsilon JAX)\psi_\varepsilon .
\end{equation}

For smooth real-valued functions $u,v$ and a smooth real tangent field
$X$ on $\Sigma$, set
\begin{equation}\label{eq:real-components}
 \eta_\varepsilon=u\psi_\varepsilon+\gamma^\Sigma(X)\psi_\varepsilon
                     +v\gamma(N)\psi_\varepsilon .
\end{equation}
In fact, by \eqref{eq:real-spherical-components}, every smooth spinor
has a unique expression in this form for either sign.

\begin{lemma}\label{lem:dirac-components}
For the spinor in \eqref{eq:real-components},
\begin{equation}\label{eq:component-dirac-last}
 \begin{aligned}
 D^\Sigma\eta_\varepsilon
  ={}&(u-\diver^\Sigma X)\psi_\varepsilon\\
     &+\gamma^\Sigma(\grad^\Sigma u-J\grad^\Sigma v+\varepsilon JAX)\psi_\varepsilon\\
     &-(v+\diver^\Sigma(JX))\gamma(N)\psi_\varepsilon .
 \end{aligned}
\end{equation}
\end{lemma}
\begin{proof}
For the term involving $X$, the second identity in
\eqref{eq:clifford-leibniz} gives
\begin{align*}
 D^\Sigma(\gamma^\Sigma(X)\psi_\varepsilon)
 ={}&\sum_{i=1}^2\gamma^\Sigma(e_i)\gamma^\Sigma(\nabla^\Sigma_{e_i}X)
              \psi_\varepsilon\\
 &+\sum_{i=1}^2\gamma^\Sigma(e_i)\gamma^\Sigma(X)
              \nabla^\Sigma_{e_i}\psi_\varepsilon .
\end{align*}
In a positive orthonormal frame put
$a_{ij}=g^\Sigma(\nabla^\Sigma_{e_i}X,e_j)$. Since
$\gamma^\Sigma(e_1)\gamma^\Sigma(e_2)=\gamma(N)$,
the endomorphism in the first sum is
\begin{align*}
 \sum_{i,j=1}^2 a_{ij}\gamma^\Sigma(e_i)\gamma^\Sigma(e_j)
  &=a_{11}\gamma^\Sigma(e_1)^2+a_{22}\gamma^\Sigma(e_2)^2
      +(a_{12}-a_{21})\gamma^\Sigma(e_1)\gamma^\Sigma(e_2)\\
  &=-(a_{11}+a_{22})\Id+(a_{12}-a_{21})\gamma(N).
\end{align*}
Here $a_{11}+a_{22}=\diver^\Sigma X$, while $\nabla^\Sigma J=0$ gives
\[
 \diver^\Sigma(JX)=\sum_i g^\Sigma(J\nabla^\Sigma_{e_i}X,e_i)
   =-a_{12}+a_{21}.
\]

For the second sum, the first identity in
\eqref{eq:surface-clifford-relations} gives
\[
 \gamma^\Sigma(e_i)\gamma^\Sigma(X)
 =-\gamma^\Sigma(X)\gamma^\Sigma(e_i)-2g^\Sigma(e_i,X)\Id .
\]
Thus, by $D^\Sigma\psi_\varepsilon=\psi_\varepsilon$ and
\eqref{eq:intrinsic-geometric-spinor},
\begin{align*}
 \sum_i\gamma^\Sigma(e_i)\gamma^\Sigma(X)\nabla^\Sigma_{e_i}\psi_\varepsilon
 &=-\gamma^\Sigma(X)D^\Sigma\psi_\varepsilon-2\nabla^\Sigma_X\psi_\varepsilon\\
 &=-\gamma^\Sigma(X)\psi_\varepsilon
       +\gamma^\Sigma(X+\varepsilon JAX)\psi_\varepsilon\\
 &=\varepsilon\gamma^\Sigma(JAX)\psi_\varepsilon .
\end{align*}
Combining the two sums gives
\begin{equation}\label{eq:dirac-tangent-field}
 \begin{aligned}
 D^\Sigma(\gamma^\Sigma(X)\psi_\varepsilon)
  ={}&-(\diver^\Sigma X)\psi_\varepsilon
       -\diver^\Sigma(JX)\gamma(N)\psi_\varepsilon\\
    &+\varepsilon\gamma^\Sigma(JAX)\psi_\varepsilon .
 \end{aligned}
\end{equation}
For the other two terms in \eqref{eq:real-components}, the product rule gives
\begin{align*}
 D^\Sigma(u\psi_\varepsilon)
   &=u\psi_\varepsilon+\gamma^\Sigma(\grad^\Sigma u)\psi_\varepsilon,\\
 D^\Sigma(v\gamma(N)\psi_\varepsilon)
   &=\gamma^\Sigma(\grad^\Sigma v)\gamma(N)\psi_\varepsilon
     +vD^\Sigma(\gamma(N)\psi_\varepsilon)\\
   &=-\gamma^\Sigma(J\grad^\Sigma v)\psi_\varepsilon
         -v\gamma(N)\psi_\varepsilon .
\end{align*}
The normal term uses \eqref{eq:normal-anticommutation} and
$D^\Sigma\psi_\varepsilon=\psi_\varepsilon$. Adding the three terms proves
\eqref{eq:component-dirac-last}.
\end{proof}

Use the same tangent field $X$ for both signs and allow $u,v$ to
vary independently for each sign. Applying the norm identity in
\eqref{eq:real-spherical-components} to $\eta_\varepsilon$ and
$D^\Sigma\eta_\varepsilon$ gives
\begin{align*}
 \mathcal Q(\eta_\varepsilon)
 ={}&\|u-\diver^\Sigma X\|^2
     +\|v+\diver^\Sigma(JX)\|^2\\
 &+\|\grad^\Sigma u-J\grad^\Sigma v+\varepsilon JAX\|^2
     -\|u\|^2-\|X\|^2-\|v\|^2.
\end{align*}
The terms independent of $u,v$ sum to
\[
 C_X=\|\diver^\Sigma X\|^2+\|\diver^\Sigma(JX)\|^2
                      +\|AX\|^2-\|X\|^2 .
\]
Since $J$ is parallel and the Hessian of $v$ is symmetric,
$\diver^\Sigma(J\grad^\Sigma v)=0$. Integration by parts therefore gives
$(\grad^\Sigma u,J\grad^\Sigma v)=0$. Using
$(J\grad^\Sigma v,JAX)=(\grad^\Sigma v,AX)$ and integrating the two
remaining gradient cross terms by parts, we obtain
\begin{align}
 \mathcal Q(\eta_\varepsilon)
 ={}&C_X+\|\grad^\Sigma u\|^2+\|\grad^\Sigma v\|^2\notag\\
    &-2\bigl(u,\diver^\Sigma(X+\varepsilon JAX)\bigr)
     +2\bigl(v,\diver^\Sigma(JX+\varepsilon AX)\bigr).
 \label{eq:fixed-scalar-form}
\end{align}

Both divergences in \eqref{eq:fixed-scalar-form} have integral zero,
so we may normalize $u$ and $v$ to have mean zero.

\begin{proposition}\label{prop:added-tests}
Fix $X$ and $\varepsilon$. Among real-valued pairs $(u,v)$ of mean
zero, $\mathcal Q(\eta_\varepsilon)$ has a unique minimizer
$(u_\varepsilon,v_\varepsilon)$, characterized by
\begin{equation}\label{eq:fixed-field-poisson}
 \begin{aligned}
  \Delta^\Sigma u_\varepsilon
    &=\diver^\Sigma(X+\varepsilon JAX),\\
  \Delta^\Sigma v_\varepsilon
    &=-\diver^\Sigma(JX+\varepsilon AX).
 \end{aligned}
\end{equation}
\end{proposition}
\begin{proof}
The right-hand sides have integral zero. Thus each equation has a
unique smooth solution of mean zero. For any other pair $(u,v)$,
integration by parts in \eqref{eq:fixed-scalar-form} shows that the
increase in $\mathcal Q$ from its value at these solutions is
\[
 \|\grad^\Sigma(u-u_\varepsilon)\|^2
 +\|\grad^\Sigma(v-v_\varepsilon)\|^2 .
\]
For mean-zero pairs it vanishes only at $(u_\varepsilon,v_\varepsilon)$.
\end{proof}

Use $(u_\varepsilon,v_\varepsilon)$ in \eqref{eq:real-components}.
Testing the Poisson equations~\eqref{eq:fixed-field-poisson} against
$u_\varepsilon$ and $v_\varepsilon$, respectively, reduces
\eqref{eq:fixed-scalar-form} to
\begin{equation}\label{eq:fixed-sign-scalar-minimum}
 \mathcal Q(\eta_\varepsilon)
   =C_X-\|\grad^\Sigma u_\varepsilon\|^2
       -\|\grad^\Sigma v_\varepsilon\|^2 .
\end{equation}
The average of the two minimum values for this $X$ is
\begin{equation}\label{eq:paired-scalar-squares}
 \frac{\mathcal Q(\eta_+)+\mathcal Q(\eta_-)}{2}
 =C_X-\frac{1}{2}\sum_{\varepsilon=\pm1}
     \bigl(\|\grad^\Sigma u_\varepsilon\|^2
                    +\|\grad^\Sigma v_\varepsilon\|^2\bigr).
\end{equation}

\subsection{The Hodge decomposition and the minimizing coefficients}

By the Hodge decomposition (see Farkas and
Kra~\cite[Chap.~II, Sec.~3]{FarkasKra}), every smooth real one-form
on $\Sigma$ has an $L^2$-orthogonal decomposition
\[
  \alpha=\mathrm{d}f+*\mathrm{d}g+h.
\]
Here $f,g$ are smooth real-valued functions, unique up to constants,
and $h$ is a real harmonic one-form. Write $Y^\flat=g^\Sigma(Y,\cdot)$
for the metric dual of $Y$ and $\delta$ for the codifferential.
Since $*(Y^\flat)=(JY)^\flat$ and $\delta(Y^\flat)=-\diver^\Sigma Y$,
the form $Y^\flat$ is harmonic
precisely when $\diver^\Sigma Y=\diver^\Sigma(JY)=0$.
Let $\mathcal H$ be the real vector space of these harmonic tangent
fields and $\Pi$ the $L^2$-orthogonal projection onto $\mathcal H$.
Applying the decomposition to $X^\flat$ and $(AX)^\flat$ gives
\begin{equation}\label{eq:all-hodge-potentials}
 \begin{aligned}
  X &=\grad^\Sigma a+J\grad^\Sigma b+V,& V&=\Pi X,\\
  AX&=\grad^\Sigma c+J\grad^\Sigma d+W,& W&=\Pi(AX).
 \end{aligned}
\end{equation}
Normalize the real-valued potentials $a,b,c,d$ to have mean zero.
Taking the divergences of the two fields and their rotations gives
\begin{equation}\label{eq:hodge-divergences}
 \begin{aligned}
 \diver^\Sigma X&=-\Delta^\Sigma a,&
 \diver^\Sigma(JX)&=\Delta^\Sigma b,\\
 \diver^\Sigma(AX)&=-\Delta^\Sigma c,&
 \diver^\Sigma(JAX)&=\Delta^\Sigma d .
 \end{aligned}
\end{equation}

Comparing \eqref{eq:hodge-divergences} with \eqref{eq:fixed-field-poisson}
and using the mean-zero normalization gives
\begin{equation}\label{eq:chosen-hodge-potentials}
 u_\varepsilon=-a+\varepsilon d,\qquad v_\varepsilon=-b+\varepsilon c .
\end{equation}
The mixed terms in the squared gradient norms have opposite signs,
so
\[
 \begin{aligned}
 \frac{1}{2}\sum_{\varepsilon=\pm1}\|\grad^\Sigma u_\varepsilon\|^2
    &=\|\grad^\Sigma a\|^2+\|\grad^\Sigma d\|^2,\\
 \frac{1}{2}\sum_{\varepsilon=\pm1}\|\grad^\Sigma v_\varepsilon\|^2
    &=\|\grad^\Sigma b\|^2+\|\grad^\Sigma c\|^2.
 \end{aligned}
\]
By orthogonality in \eqref{eq:all-hodge-potentials},
\begin{align*}
 \|X\|^2&=\|\grad^\Sigma a\|^2+\|\grad^\Sigma b\|^2+\|V\|^2,\\
 \|AX\|^2&=\|\grad^\Sigma c\|^2+\|\grad^\Sigma d\|^2+\|W\|^2 .
\end{align*}

Using these identities and \eqref{eq:hodge-divergences} in
\eqref{eq:paired-scalar-squares}, we obtain
\begin{align}
 \frac{\mathcal Q(\eta_+)+\mathcal Q(\eta_-)}{2}
 ={}&\|\Delta^\Sigma a\|^2+\|\Delta^\Sigma b\|^2\notag\\
    &-2\|\grad^\Sigma a\|^2-2\|\grad^\Sigma b\|^2+\|W\|^2-\|V\|^2 .
 \label{eq:paired-defect-last}
\end{align}

Substituting \eqref{eq:chosen-hodge-potentials} and
$JAX=J\grad^\Sigma c-\grad^\Sigma d+JW$ into the tangential component
of \eqref{eq:component-dirac-last} gives
\[
 \grad^\Sigma u_\varepsilon-J\grad^\Sigma v_\varepsilon+\varepsilon JAX
      =-\grad^\Sigma a+J\grad^\Sigma b+\varepsilon JW .
\]
Using \eqref{eq:hodge-divergences} in the scalar and normal components
then yields
\begin{align}
 D^\Sigma\eta_\varepsilon
    ={}&(\Delta^\Sigma a-a+\varepsilon d)\psi_\varepsilon\notag\\
     &+\gamma^\Sigma(-\grad^\Sigma a+J\grad^\Sigma b+\varepsilon JW)
          \psi_\varepsilon\notag\\
     &+(b-\Delta^\Sigma b-\varepsilon c)\gamma(N)\psi_\varepsilon .
 \label{eq:all-hodge-image}
\end{align}

\subsection{The harmonic part of the tangent field}

For a prescribed $f$ we seek a harmonic field $V$ such that
$X=\grad^\Sigma f+V$ has $W=\Pi(AX)=0$ in \eqref{eq:paired-defect-last}.
By the Hodge theorem, $\dim_{\R}\mathcal H=b_1(\Sigma)=2g$, where $g$
is the genus of $\Sigma$. In an $L^2$-orthonormal basis
$H_1,\ldots,H_{2g}$ of $\mathcal H$, the map $V\mapsto\Pi(AV)$ has matrix
\[
 M_{ij}=(AH_j,H_i)=\int_\Sigma g^\Sigma(AH_j,H_i)\,dA.
\]
It is real and symmetric because $A$ is self-adjoint.

\begin{proposition}\label{prop:harmonic-remainder}
The matrix $M$ is invertible. For every smooth real-valued function
$f$ of mean zero there is a unique $V\in\mathcal H$ such that
$\Pi\bigl(A(\grad^\Sigma f+V)\bigr)=0$. For this $V$,
\begin{equation}\label{eq:sharp-harmonic-remainder}
 \|\Delta^\Sigma f\|^2\geq 2\|\grad^\Sigma f\|^2+\|V\|^2 .
\end{equation}
\end{proposition}
\begin{proof}
First take $X=V=\sum_j t_jH_j$ harmonic. Then $a=b=0$ and
$W=\Pi(AV)$ has coefficient vector $Mt$ in the chosen basis.
Thus \eqref{eq:paired-defect-last} gives
\begin{equation}\label{eq:harmonic-lower}
 |Mt|^2-|t|^2
 =\frac{\mathcal Q(\eta_+)+\mathcal Q(\eta_-)}{2}\geq0 .
\end{equation}
Hence $|Mt|\geq |t|$ for every $t\in\R^{2g}$, and $M$ is invertible.

Now let $X=\grad^\Sigma f+V$, where $V$ has coefficient vector $t$.
Set $p_i=(A\grad^\Sigma f,H_i)$. The coefficient vector of
$W=\Pi(AX)$ is $p+Mt$, so $W=0$ precisely when $t=-M^{-1}p$.
With this $V$, the identity~\eqref{eq:paired-defect-last} has $a=f$,
$b=0$, and $W=0$, giving
\[
 0\leq\frac{\mathcal Q(\eta_+)+\mathcal Q(\eta_-)}{2}
   =\|\Delta^\Sigma f\|^2-2\|\grad^\Sigma f\|^2-\|V\|^2 .
\]
This proves \eqref{eq:sharp-harmonic-remainder}.
\end{proof}

\subsection{The first Laplace eigenspace}

\begin{proof}[Proof of Theorem~\ref{thm:scalar}]
Let $f$ be a real eigenfunction for
$\lambda=\lambda_1(\Delta^\Sigma)>0$. Since $f$ has mean zero,
Proposition~\ref{prop:harmonic-remainder} and integration by parts give
\begin{equation}\label{eq:fourth-order-last}
 \lambda^2\|f\|^2=\|\Delta^\Sigma f\|^2
       \geq 2\|\grad^\Sigma f\|^2=2\lambda\|f\|^2 .
\end{equation}
Thus $\lambda\geq2$. Since $\Delta^\Sigma F=2F$ and at least one
coordinate of $F$ is nonconstant, $2$ is an eigenvalue. Hence
$\lambda=2$.

Now let $f$ be any real solution of $\Delta^\Sigma f=2f$, and take
$V$ as in Proposition~\ref{prop:harmonic-remainder}. Integration by parts gives
$\|\Delta^\Sigma f\|^2=2\|\grad^\Sigma f\|^2$, so
\eqref{eq:sharp-harmonic-remainder} forces $V=0$.
Hence $X=\grad^\Sigma f$, and the choice of $V$ gives
$W=\Pi(A\grad^\Sigma f)=0$. By \eqref{eq:paired-defect-last}, the
nonnegative quantities $\mathcal Q(\eta_+)$ and $\mathcal Q(\eta_-)$
have average zero. Thus
\begin{equation}\label{eq:equality-two-tests}
 \Pi(A\grad^\Sigma f)=0,\qquad
 \mathcal Q(\eta_+)=\mathcal Q(\eta_-)=0 .
\end{equation}

Let $c,d$ denote the mean-zero Hodge potentials of
$A\grad^\Sigma f=\grad^\Sigma c+J\grad^\Sigma d$. The two spinors in
\eqref{eq:equality-two-tests} are
\[
 \eta_\varepsilon=(-f+\varepsilon d)\psi_\varepsilon
      +\gamma^\Sigma(\grad^\Sigma f)\psi_\varepsilon
      +\varepsilon c\gamma(N)\psi_\varepsilon .
\]
Since $(D^\Sigma)^2-\Id$ is nonnegative and self-adjoint,
\eqref{eq:equality-two-tests} gives
$(D^\Sigma)^2\eta_\varepsilon=\eta_\varepsilon$. Formula
\eqref{eq:all-hodge-image} now gives
\begin{align*}
 D^\Sigma\eta_\varepsilon
   &=(f+\varepsilon d)\psi_\varepsilon
         -\gamma^\Sigma(\grad^\Sigma f)\psi_\varepsilon
         -\varepsilon c\gamma(N)\psi_\varepsilon,\\
 (D^\Sigma+\Id)\eta_\varepsilon&=2\varepsilon d\psi_\varepsilon .
\end{align*}
Apply $D^\Sigma-\Id$ to the second line. Since
$D^\Sigma\psi_\varepsilon=\psi_\varepsilon$, this yields
\[
 0=((D^\Sigma)^2-\Id)\eta_\varepsilon
   =2\varepsilon\gamma^\Sigma(\grad^\Sigma d)\psi_\varepsilon .
\]
By \eqref{eq:surface-clifford-relations} and $|\psi_\varepsilon|=1$,
$|\grad^\Sigma d|=|\gamma^\Sigma(\grad^\Sigma d)\psi_\varepsilon|=0$.
Since $d$ has mean zero, $d=0$ and
\begin{equation}\label{eq:grad-c-last}
 \grad^\Sigma c=A\grad^\Sigma f .
\end{equation}

Differentiating
\eqref{eq:grad-c-last} gives
\[
 (\nabla^\Sigma)^2c(X,Y)
  =g^\Sigma((\nabla_X^\Sigma A)\grad^\Sigma f,Y)
    +(\nabla^\Sigma)^2f(X,AY).
\]
The first term is symmetric in $X,Y$ by self-adjointness of
$\nabla_X^\Sigma A$ and the Codazzi identity
$(\nabla_X^\Sigma A)Y=(\nabla_Y^\Sigma A)X$. Symmetry of the Hessian
of $c$ therefore gives
\[
 (\nabla^\Sigma)^2f(X,AY)=(\nabla^\Sigma)^2f(Y,AX).
\]
At each point of $\{k>0\}$, choose an orthonormal basis $(e_1,e_2)$
with $Ae_1=ke_1$ and $Ae_2=-ke_2$. Taking $X=e_1$ and $Y=e_2$ in
the preceding identity gives $2k(\nabla^\Sigma)^2f(e_1,e_2)=0$.
Thus the Hessian is diagonal in this basis. Since its trace is $-2f$,
its trace-free part $(\nabla^\Sigma)^2f+fg^\Sigma$ is a multiple of
$\mathrm{II}$. Taking the inner product with $\mathrm{II}$ and using
$|\mathrm{II}|^2=2k^2$, we obtain
\begin{equation}\label{eq:hessian-q}
 (\nabla^\Sigma)^2f=-fg^\Sigma+q\,\mathrm{II},\qquad
 q=\frac{\langle(\nabla^\Sigma)^2f,\mathrm{II}\rangle}{2k^2}
 \qquad\text{on }\{k>0\}.
\end{equation}

Take the divergence of \eqref{eq:hessian-q} on $\{k>0\}$.
For any tangent field $Y$, the contracted Ricci
identity~\eqref{eq:contracted-ricci} with $\Delta^\Sigma f=2f$ and
$K=1-k^2$ gives
\[
 \sum_i\bigl(\nabla^\Sigma_{e_i}(\nabla^\Sigma)^2f\bigr)(e_i,Y)
 =-Y(2f)+K\,Y(f)=-(1+k^2)Y(f).
\]
The term $-fg^\Sigma$ in the Hessian identity contributes $-Y(f)$.
For the term $q\,\mathrm{II}$, the product rule gives
\begin{align*}
 \sum_i\bigl(\nabla^\Sigma_{e_i}(q\,\mathrm{II})\bigr)(e_i,Y)
 &=\sum_i e_i(q)\,g^\Sigma(Ae_i,Y)
   +q\sum_i g^\Sigma\bigl((\nabla^\Sigma_{e_i}A)e_i,Y\bigr)\\
 &=g^\Sigma(A\grad^\Sigma q,Y)+q\,Y(\tr A)
  =g^\Sigma(A\grad^\Sigma q,Y).
\end{align*}
The last line uses \eqref{eq:contracted-codazzi} and minimality.
Equating the divergences gives $A\grad^\Sigma q=-k^2\grad^\Sigma f$. Applying
$A$, using $A^2=k^2\Id$ and dividing by $k^2$ on $\{k>0\}$, we obtain
\[
 \grad^\Sigma q=-A\grad^\Sigma f=-\grad^\Sigma c
\]
by \eqref{eq:grad-c-last}.

In positive genus $A\not\equiv0$, so the Hopf differential has
only finitely many zeros, and their complement $\{k>0\}$ is connected. Hence $q=C-c$
there for a single constant $C$. The smooth function $h=c-C$ on
$\Sigma$ agrees with $-q$ on $\{k>0\}$. With this substitution,
the Hessian identity in \eqref{eq:hessian-q} extends to the umbilics
by continuity. Together with \eqref{eq:grad-c-last}, it gives
\begin{equation}\label{eq:hessian-system}
 (\nabla^\Sigma)^2f+fg^\Sigma+h\,\mathrm{II}=0,\qquad
 \grad^\Sigma h=A\grad^\Sigma f
 \qquad\text{on }\Sigma .
\end{equation}
To recover the ambient vector, set
\[
 a_f=fF+dF(\grad^\Sigma f)-hN.
\]
The Euclidean Gauss and Weingarten formulas
\eqref{eq:euclidean-gauss} and \eqref{eq:weingarten} give
\begin{align*}
 \nabla^4_{dF(X)}a_f
 &=\bigl(Xf-g^\Sigma(X,\grad^\Sigma f)\bigr)F
    +dF\bigl(fX+\nabla_X^\Sigma\grad^\Sigma f+hAX\bigr)\\
 &\qquad+g^\Sigma(A\grad^\Sigma f-\grad^\Sigma h,X)N .
\end{align*}
The radial coefficient vanishes by definition of the gradient, and
\eqref{eq:hessian-system} makes the tangential and normal components
zero. Thus $a_f$ is
constant and $f=\langle F,a_f\rangle_{\R^4}$. The converse follows
from $\Delta^\Sigma F=2F$.
In positive genus the four coordinates are linearly independent. Indeed,
a nontrivial relation would imply that  the image lies in an equatorial two-sphere.
\end{proof}

\section{The Dirac estimate on the polar immersion}\label{sec:polar-estimate}

Let $N$ be the polar immersion of a minimal torus
$F\colon\Sigma\to S^3$. By Lemma~\ref{lem:polar}, $N$ is minimal,
its metric is $\widetilde g=k^2g^\Sigma$, and its positive principal
curvature is $\widetilde k=\frac{1}{k}$. We use the spinor bundle
$\mathbb S\widetilde\Sigma$ for the spin structure induced by $N$.
As before, $dA$ denotes the area measure of $g^\Sigma$.

\begin{proposition}[The polar Dirac estimate]\label{prop:polar-estimate}
If $\lambda_1(\Delta^\Sigma)>1$, then
\[
  \lambda_1\bigl((D^{\widetilde\Sigma})^2\bigr)=1 .
\]
\end{proposition}
\begin{proof}
Let $\widetilde\psi_a^\varepsilon$ be the frame spinors
\eqref{eq:geometric-frame} for $N$. For a smooth section $\Phi$ of
$\mathbb S\widetilde\Sigma$, set
$\widetilde f_a^\varepsilon=\langle\Phi,\widetilde\psi_a^\varepsilon\rangle$.
The conformal change $\widetilde g=k^2g^\Sigma$ gives
\[
 |\grad^{\widetilde\Sigma} f|_{\widetilde g}^2\,dA_{\widetilde g}
       =|\grad^\Sigma f|^2\,dA,\qquad
 \widetilde k^2\,dA_{\widetilde g}=dA .
\]
Applying the coefficient identity~\eqref{eq:coefficient-energy} to
$N$ and integrating the Dirac term by parts with respect to
$dA_{\widetilde g}$ gives
\begin{equation}\label{eq:polar-energy}
 \begin{aligned}
 &2\int_{\widetilde\Sigma}
       \bigl(|D^{\widetilde\Sigma}\Phi|^2
             -\langle D^{\widetilde\Sigma}\Phi,\Phi\rangle\bigr)
              \,dA_{\widetilde g}\\
 &\qquad=\sum_{\varepsilon=\pm1}\sum_{a=1}^2
       \int_\Sigma |\grad^\Sigma\widetilde f_a^\varepsilon|^2\,dA
           -2\int_\Sigma|\Phi|^2\,dA .
 \end{aligned}
\end{equation}

Applying \eqref{eq:weighted-frames} to $N$ and using
$\widetilde k^2\,dA_{\widetilde g}=dA$, we obtain
\[
 \int_\Sigma\langle\widetilde\psi_b^\sigma,
              \widetilde\psi_a^\varepsilon\rangle\,dA
  =\operatorname{Area}(\Sigma,g^\Sigma)\,\delta_{ab}\delta_{\sigma\varepsilon}.
\]
To apply the Poincar\'e inequality on $(\Sigma,g^\Sigma)$, subtract
the $L^2(dA)$ projection of $\Phi$ onto the span of these four
sections. Set
\[
 c_a^\varepsilon
   =\frac{1}{\operatorname{Area}(\Sigma,g^\Sigma)}
                \int_\Sigma\widetilde f_a^\varepsilon\,dA,\qquad
 \Phi_0=\Phi-\sum_{\varepsilon=\pm1}\sum_{a=1}^2
                   c_a^\varepsilon\widetilde\psi_a^\varepsilon .
\]
Then each coefficient
$f_{0,a}^\varepsilon=\langle\Phi_0,\widetilde\psi_a^\varepsilon\rangle$
has mean zero with respect to $dA$. Put
$L=(D^{\widetilde\Sigma})^2-D^{\widetilde\Sigma}$.
The frame spinors have eigenvalue $1$, so $L(\Phi-\Phi_0)=0$.
Self-adjointness of $L$ in $L^2(dA_{\widetilde g})$ gives
\[
 \begin{aligned}
  \langle L\Phi,\Phi\rangle_{L^2}
    -\langle L\Phi_0,\Phi_0\rangle_{L^2}
   &=\langle L\Phi_0,\Phi-\Phi_0\rangle_{L^2}\\
   &=\langle\Phi_0,L(\Phi-\Phi_0)\rangle_{L^2}=0 .
 \end{aligned}
\]

Now apply the scalar Poincar\'e inequality to the real and imaginary
parts of each $f_{0,a}^\varepsilon$. For each sign the frame is
unitary, so $\sum_a|f_{0,a}^\varepsilon|^2=|\Phi_0|^2$. Hence
\begin{align*}
 \sum_{\varepsilon,a}\int_\Sigma |\grad^\Sigma f_{0,a}^\varepsilon|^2\,dA
 &\geq\lambda_1(\Delta^\Sigma)\sum_{\varepsilon,a}\int_\Sigma
        |f_{0,a}^\varepsilon|^2\,dA\\
 &=2\lambda_1(\Delta^\Sigma)\int_\Sigma |\Phi_0|^2\,dA .
\end{align*}
Substitute this bound into \eqref{eq:polar-energy} for $\Phi_0$.
Since $\langle L\Phi_0,\Phi_0\rangle_{L^2}=\langle L\Phi,\Phi\rangle_{L^2}$,
we obtain
\begin{equation}\label{eq:polar-poincare}
 \int_{\widetilde\Sigma}\bigl(|D^{\widetilde\Sigma}\Phi|^2-
        \langle D^{\widetilde\Sigma}\Phi,\Phi\rangle\bigr)
      \,dA_{\widetilde g}
 \geq \bigl(\lambda_1(\Delta^\Sigma)-1\bigr)\int_\Sigma |\Phi_0|^2\,dA .
\end{equation}
Now let $\Phi$ be a nonzero eigenspinor of $D^{\widetilde\Sigma}$
with eigenvalue $\lambda$. The left-hand
side of \eqref{eq:polar-poincare} is
$\lambda(\lambda-1)\|\Phi\|_{L^2(dA_{\widetilde g})}^2$, so the
inequality excludes $0<\lambda<1$. If $\lambda=0$, the strict bound
$\lambda_1(\Delta^\Sigma)>1$ forces $\Phi_0=0$. Then $\Phi$ lies in
the span of the $1$-eigenspinors, so $\Phi=D^{\widetilde\Sigma}\Phi=0$,
a contradiction.

Since $F$ is the oriented unit normal along $N$,
\eqref{eq:normal-anticommutation} gives
\begin{equation}\label{eq:polar-normal-pair}
 D^{\widetilde\Sigma}\bigl(\gamma(F)\Phi\bigr)
 =-\gamma(F)D^{\widetilde\Sigma}\Phi
 =-\lambda\,\gamma(F)\Phi .
\end{equation}
Since $\gamma(F)$ is unitary, \eqref{eq:polar-normal-pair} rules out
eigenvalues in $(-1,0)$ as well. Since the frame spinors have eigenvalue $1$, the spectral description
following Theorem~\ref{thm:lichnerowicz} gives
$\lambda_1\bigl((D^{\widetilde\Sigma})^2\bigr)=1$.
\end{proof}

\begin{remark}
When $\lambda_1(\Delta^\Sigma)=1$, \eqref{eq:polar-poincare} still
excludes $(0,1)$ and \eqref{eq:polar-normal-pair} excludes $(-1,0)$.
The strict inequality is used only to exclude nonzero harmonic spinors.
\end{remark}

\section{Proof of the main theorem}\label{sec:lawson-proof}
\begin{proof}[Proof of Theorem~\ref{thm:lawson}]
Let $F\colon\Sigma\to S^3$ be an embedded minimal torus. The eigenvalue
estimate in \cite[Theorem~5.1]{BrendleSurvey} gives
$\lambda_1(\Delta^\Sigma)>1$. Proposition~\ref{prop:polar-estimate}
therefore gives $\lambda_1((D^{\widetilde\Sigma})^2)=1$ for the
polar immersion $N$. By Theorem~\ref{thm:scalar},
$\lambda_1(\Delta^{\widetilde\Sigma})=2$ and the coordinate functions
of $N$ span its first eigenspace. The theorem of Montiel and
Ros~\cite[Theorem~4]{MontielRos} now identifies $N$ as a Clifford
embedding. Its polar $F$ is therefore a Clifford embedding as well.
\end{proof}

\appendix
\section{The lowest eigenvalue of the squared Dirac operator on the torus double covers in Lawson's family}
\label{app:lawson}

Let $\Sigma=\mathbb R^2/(2\pi\mathbb Z)^2$. For coprime positive
integers $m,n$, Lawson~\cite[Eq.~(7.1) and Theorem~3]{LawsonSurfaces}
gives the minimal immersion
\[
 F_{m,n}(x,y)
 =\bigl(\cos y\,e^{imx},\,\sin y\,e^{inx}\bigr)
 \in S^3\subset\mathbb C^2 .
\]
The torus $\Sigma$ is a double cover of Lawson's ruled surface
$\tau_{m,n}$, which is a torus for $m,n$ both odd and a Klein bottle
for $mn$ even. The estimate below is on this double cover. With
$p(y)=\sqrt{m^2\cos^2y+n^2\sin^2y}$ and $t(y)=\int_0^y \frac{1}{p(s)}\,ds$,
the induced metric is
\[
 g^\Sigma=p(y)^2\,dx^2+dy^2=p(y)^2g_0,\qquad g_0=dx^2+dt^2 .
\]
In $(x,t)$ the period vectors are $(2\pi,0)$ and $(0,t(2\pi))$.
Let $D_0$ be the flat Dirac operator and $s$ a parallel unit spinor
on the universal cover. Following the argument of Agricola and
Friedrich~\cite[proof of Theorem~4]{AgricolaFriedrich}, take
\[
 \phi=\exp\!\left(\frac{i}{2}(\varepsilon_1x+\varepsilon_2y)\right)s,\qquad
 \varepsilon_1,\varepsilon_2\in\{0,1\}.
\]
In the parallel frame $(\partial_x,\partial_t)$, translation by the
$j$th period multiplies $\phi$ by $(-1)^{\varepsilon_j}$.
The four choices give the four spin structures on $\Sigma$. For each choice,
$D_0$ and $D^\Sigma$ refer to that spin structure with metrics $g_0$ and
$g^\Sigma$, respectively. The
derivatives of the phase with respect to $x$ and $t$ are
$\frac{\varepsilon_1}{2}$ and $\frac{\varepsilon_2p}{2}$, since $dy=p\,dt$. Hence
$|D_0\phi|^2=\frac{\varepsilon_1^2+\varepsilon_2^2p^2}{4}$.

Under the conformal identification, $\psi=\frac{\phi}{\sqrt{p}}$ satisfies
$D^\Sigma\psi=\frac{D_0\phi}{p\sqrt{p}}$. Since $|\phi|=1$ and
$dA=p\,dx\,dy$, we have
\[
 |\psi|^2\,dA=dx\,dy,\qquad
 |D^\Sigma\psi|^2\,dA
 =\frac{|D_0\phi|^2}{p^2}\,dx\,dy
 =\frac{1}{4}\left(\frac{\varepsilon_1^2}{p^2}
                     +\varepsilon_2^2\right)dx\,dy .
\]
Thus $\int_\Sigma|\psi|^2\,dA=4\pi^2$. Integrating the numerator first
in $x$, we obtain
\begin{align*}
 \lambda_1\bigl((D^\Sigma)^2\bigr)
 &\leq\frac{\int_\Sigma |D^\Sigma\psi|^2\,dA}
            {\int_\Sigma |\psi|^2\,dA}\\
 &=\frac{1}{8\pi}\int_0^{2\pi}
     \left(\frac{\varepsilon_1^2}{p(y)^2}+\varepsilon_2^2\right)dy
 =\frac{1}{4}\left(\frac{\varepsilon_1^2}{mn}+\varepsilon_2^2\right).
\end{align*}
In the last equality we used symmetry and the substitution $u=\tan y$
on the first quadrant to obtain
\[
 \int_0^{2\pi}\frac{dy}{p(y)^2}
 =4\int_0^\infty\frac{du}{m^2+n^2u^2}
 =\frac{2\pi}{mn}.
\]
The largest of the four trial quotients occurs at
$(\varepsilon_1,\varepsilon_2)=(1,1)$. Since $mn\geq2$ when
$(m,n)\ne(1,1)$, every spin structure on $\Sigma$ satisfies
\[
 \lambda_1\bigl((D^\Sigma)^2\bigr)
 \leq\frac{1}{4}\left(1+\frac{1}{mn}\right)
 \leq\frac{3}{8}<1 .
\]

\vspace{0.5cm}
\textbf{\Large Declarations}

\vspace{0.2cm}
\textbf{Conflict of interest.} The author declares no conflict of interest.

\vspace{0.1cm}

\textbf{Generative AI use}
This work began during the author's doctoral studies as a search for an alternative to Brendle's two-point function proof ~\cite{Brendle} of the Lawson conjecture. The author used ChatGPT (OpenAI) to correct
grammatical errors and improve both the writing and the readability of the manuscript.
The author takes full responsibility for its final content.

\vspace{0.1cm}

\textbf{Data availability.} Data sharing is not applicable to this article, as no 
datasets were generated or analyzed during this study.

\raggedbottom


\begin{thebibliography}{10}

\bibitem{AgricolaAmmannFriedrich}
{\sc I.~Agricola, B.~Ammann, and T.~Friedrich}, {\em A comparison of the
  eigenvalues of the {Dirac} and {Laplace} operators on a two-dimensional
  torus}, Manuscripta Math., 100 (1999), pp.~231--258.

\bibitem{AgricolaFriedrich}
{\sc I.~Agricola and T.~Friedrich}, {\em Upper bounds for the first eigenvalue
  of the {Dirac} operator on surfaces}, J. Geom. Phys., 30 (1999), pp.~1--22.

\bibitem{Ammann}
{\sc B.~Ammann}, {\em {Dirac} eigenvalue estimates on two-tori}, J. Geom.
  Phys., 51 (2004), pp.~372--386.

\bibitem{AmmannBar}
{\sc B.~Ammann and C.~B{\"a}r}, {\em {Dirac} eigenvalue estimates on surfaces},
  Math. Z., 240 (2002), pp.~423--449.

\bibitem{AmmannHumbert}
{\sc B.~Ammann and E.~Humbert}, {\em The first conformal {Dirac} eigenvalue on
  2-dimensional tori}, J. Geom. Phys., 56 (2006), pp.~623--642.

\bibitem{Bar}
{\sc C.~B{\"a}r}, {\em Extrinsic bounds for eigenvalues of the {Dirac}
  operator}, Ann. Global Anal. Geom., 16 (1998), pp.~573--596.

\bibitem{BarrosBessa}
{\sc A.~Barros and G.~P. Bessa}, {\em Estimates of the first eigenvalue of
  minimal hypersurfaces of {$S^{n+1}$}}, Mat. Contemp., 17 (1999), pp.~71--75.

\bibitem{BourguignonHijaziEtAl}
{\sc J.-P.~Bourguignon, O.~Hijazi, J.-L.~Milhorat, A.~Moroianu, and
  S.~Moroianu}, {\em A Spinorial Approach to Riemannian and Conformal
  Geometry}, EMS Monographs in Mathematics, European Mathematical
  Society, Z{\"u}rich, 2015.

\bibitem{Brendle}
{\sc S.~Brendle}, {\em Embedded minimal tori in {$S^3$} and the {Lawson}
  conjecture}, Acta Math., 211 (2013), pp.~177--190.

\bibitem{BrendleSurvey}
\leavevmode\vrule height 2pt depth -1.6pt width 23pt, {\em Minimal surfaces in
  {$S^3$}: a survey of recent results}, Bull. Math. Sci., 3 (2013),
  pp.~133--171.

\bibitem{Calabi}
{\sc E.~Calabi}, {\em Minimal immersions of surfaces in {Euclidean} spheres},
  J. Differential Geometry, 1 (1967), pp.~111--125.

\bibitem{ChoeSoret}
{\sc J.~Choe and M.~Soret}, {\em First eigenvalue of symmetric minimal surfaces
  in {$\mathbb{S}^3$}}, Indiana Univ. Math. J., 58 (2009), pp.~269--282.

\bibitem{ChoiSchoen}
{\sc H.~I. Choi and R.~Schoen}, {\em The space of minimal embeddings of a
  surface into a three-dimensional manifold of positive {Ricci} curvature},
  Invent. Math., 81 (1985), pp.~387--394.

\bibitem{ChoiWang}
{\sc H.~I. Choi and A.-N. Wang}, {\em A first eigenvalue estimate for minimal
  hypersurfaces}, J. Differential Geom., 18 (1983), pp.~559--562.

\bibitem{DuncanSireSpruck}
{\sc J.~A.~J. Duncan, Y.~Sire, and J.~Spruck}, {\em An improved eigenvalue
  estimate for embedded minimal hypersurfaces in the sphere}, Int. Math. Res.
  Not. IMRN, 2024 (2024), pp.~12556--12567.

\bibitem{FarkasKra}
{\sc H.~M. Farkas and I.~Kra}, {\em Riemann Surfaces}, vol.~71 of Graduate
  Texts in Mathematics, Springer-Verlag, New York, 2nd~ed., 1992.

\bibitem{FraserSchoen}
{\sc A.~Fraser and R.~Schoen}, {\em Sharp eigenvalue bounds and minimal
  surfaces in the ball}, Invent. Math., 203 (2016), pp.~823--890.

\bibitem{GeYang}
{\sc J.~Ge and X.~Yang}, {\em The first positive eigenvalue of the {Dirac}
  operator on isoparametric hypersurfaces in the unit sphere}, 2026.
\newblock \href{https://arxiv.org/abs/2611.38512}{arXiv:2611.38512}.

\bibitem{GinouxSU}
{\sc N.~Ginoux}, {\em The spectrum of the {Dirac} operator on
  {$\mathrm{SU}_2/Q_8$}}, Manuscripta Math., 125 (2008), pp.~383--409.

\bibitem{GinouxHabibRaulot}
{\sc N.~Ginoux, G.~Habib, and S.~Raulot}, {\em A new upper bound for the
  {Dirac} operators on hypersurfaces}, Pacific J. Math., 278 (2015),
  pp.~79--101.

\bibitem{HauswirthKilianSchmidt}
{\sc L.~Hauswirth, M.~Kilian, and M.~U. Schmidt}, {\em Mean-convex {Alexandrov}
  embedded constant mean curvature tori in the 3-sphere}, Proc. Lond. Math.
  Soc. (3), 112 (2016), pp.~588--622.

\bibitem{HijaziMontielZhang}
{\sc O.~Hijazi, S.~Montiel, and X.~Zhang}, {\em {Dirac} operator on embedded
  hypersurfaces}, Math. Res. Lett., 8 (2001), pp.~195--208.

\bibitem{JimenezTapiaZhou}
{\sc A.~Jim{\'e}nez, C.~Tapia~Chinchay, and D.~Zhou}, {\em A lower bound for
  the first eigenvalue of a minimal hypersurface in the sphere}, Rev. Mat.
  Iberoam., 42 (2026), pp.~261--278.

\bibitem{KapouleasMcGrath}
{\sc N.~Kapouleas and P.~McGrath}, {\em New minimal surface doublings of the
  {Clifford} torus and contributions to questions of {Yau}}, 2024.
\newblock \href{https://arxiv.org/abs/2411.00613}{arXiv:2411.00613}.

\bibitem{KarcherPinkallSterling}
{\sc H.~Karcher, U.~Pinkall, and I.~Sterling}, {\em New minimal surfaces in
  {$S^3$}}, J. Differential Geom., 28 (1988), pp.~169--185.

\bibitem{KarpukhinKusnerMcGrathStern}
{\sc M.~Karpukhin, R.~Kusner, P.~McGrath, and D.~Stern}, {\em Embedded minimal
  surfaces in {$\mathbb{S}^3$} and {$\mathbb{B}^3$} via equivariant eigenvalue
  optimization}, Invent. Math. (2026).
\newblock
  \href{https://doi.org/10.1007/s00222-026-01458-w}{doi:10.1007/s00222-026-01458-w}.

\bibitem{KusnerMcGrath}
{\sc R.~Kusner and P.~McGrath}, {\em On {Steklov} eigenspaces for free boundary
  minimal surfaces in the unit ball}, Amer. J. Math., 146 (2024),
  pp.~1275--1293.

\bibitem{LawsonSurfaces}
{\sc H.~B. Lawson, Jr.}, {\em Complete minimal surfaces in {$S^3$}}, Ann. of
  Math. (2), 92 (1970), pp.~335--374.

\bibitem{Lawson}
\leavevmode\vrule height 2pt depth -1.6pt width 23pt, {\em The unknottedness of
  minimal embeddings}, Invent. Math., 11 (1970), pp.~183--187.

\bibitem{LawsonMichelsohn}
{\sc H.~B. Lawson, Jr. and M.-L. Michelsohn}, {\em Spin Geometry}, vol.~38 of
  Princeton Mathematical Series, Princeton University Press, Princeton, NJ,
  1989.

\bibitem{Lichnerowicz}
{\sc A.~Lichnerowicz}, {\em Spineurs harmoniques}, C. R. Acad. Sci. Paris, 257
  (1963), pp.~7--9.

\bibitem{MarquesNeves}
{\sc F.~C. Marques and A.~Neves}, {\em Min-max theory and the {Willmore}
  conjecture}, Ann. of Math. (2), 179 (2014), pp.~683--782.

\bibitem{MontielRos}
{\sc S.~Montiel and A.~Ros}, {\em Minimal immersions of surfaces by the first
  eigenfunctions and conformal area}, Invent. Math., 83 (1986), pp.~153--166.

\bibitem{Pigazzini}
{\sc A.~Pigazzini}, {\em {Yau}'s conjecture for the stacked {Clifford} tori of
  {Wiygul}}, 2026.
\newblock \href{https://arxiv.org/abs/2609.07423}{arXiv:2609.07423}.

\bibitem{Reilly}
{\sc R.~C. Reilly}, {\em Applications of the {Hessian} operator in a
  {Riemannian} manifold}, Indiana Univ. Math. J., 26 (1977), pp.~459--472.

\bibitem{Ros}
{\sc A.~Ros}, {\em A two-piece property for compact minimal surfaces in a
  three-sphere}, Indiana Univ. Math. J., 44 (1995), pp.~841--849.

\bibitem{Urbano}
{\sc F.~Urbano}, {\em Minimal surfaces with low index in the three-dimensional
  sphere}, Proc. Amer. Math. Soc., 108 (1990), pp.~989--992.

\bibitem{Wiygul}
{\sc D.~Wiygul}, {\em Minimal surfaces in the 3-sphere by stacking {Clifford}
  tori}, J. Differential Geom., 114 (2020), pp.~467--549.

\bibitem{Yau}
{\sc S.-T. Yau}, {\em Problem section}, in Seminar on Differential Geometry,
  S.-T. Yau, ed., vol.~102 of Annals of Mathematics Studies, Princeton
  University Press, Princeton, NJ, 1982, pp.~669--706.

\bibitem{ZhaoHypersurfaces}
{\sc Y.~Zhao}, {\em The first eigenvalue of embedded minimal hypersurfaces in
  the unit sphere}, 2026.
\newblock \href{https://arxiv.org/abs/2603.20890v2}{arXiv:2603.20890v2}.

\bibitem{Zhao}
\leavevmode\vrule height 2pt depth -1.6pt width 23pt, {\em First eigenvalue of
  embedded minimal surfaces in {$S^3$}}, Acta Math. Sin. (Engl. Ser.), 42
  (2026), pp.~2025--2037.

\end{thebibliography}
\end{document}